\documentclass[12pt,letterpaper]{article}

\usepackage{renstyles}

\graphicspath{{./}{../}{../Figures/}{./Figures}}

\usetikzlibrary{arrows.meta,decorations.pathreplacing,calc,positioning} 
\newif\ifProofMarks
\ifdefined\VnineClean
  \ifdefined\VninePurpleOnly\ProofMarkstrue\fi
\else
  \ProofMarkstrue
\fi
\definecolor{proofpurple}{RGB}{119,30,167}
\ifProofMarks
  \newcommand{\ProofAdd}[1]{{\color{proofpurple}\hypersetup{citecolor=proofpurple,linkcolor=proofpurple}#1}}
  \newcommand{\ProofDel}[1]{\ProofAdd{\sout{#1}}}

  \tikzset{proofguide/.style={draw=proofpurple}}
\else
  \newcommand{\ProofAdd}[1]{#1}
  \newcommand{\ProofDel}[1]{}

  \tikzset{proofguide/.style={}}
\fi 

\newtheorem{invproblem}{Inverse Problem}

\crefname{invproblem}{Inverse Problem}{Inverse Problems}
\Crefname{invproblem}{Inverse Problem}{Inverse Problems}
\newcommand{\Haus}{d_{\mathcal H}}    

\title{An Excursion into Inverse Problems for Nonlinear PDEs}
\author{
Kui Ren\thanks{Department of Applied Physics and Applied Mathematics, Columbia University, New York, NY 10027; kr2002@columbia.edu}
}

\begin{document}


\maketitle



\begin{abstract}

We provide an (obviously biased) review of recent advances in inverse problems for nonlinear partial differential equations (PDEs). Such problems pose new challenges to the classical theory of inverse problems, since a nonlinear forward problem often admits multiple solutions for the same boundary or initial datum. Data in these new inverse problems could consist of the full Cauchy graph, measurements on a physically selected branch, or measurements on a hidden (unlabeled) branch. For several classes of nonlinear PDEs, we discuss how multiple solutions arise and what can be reconstructed from these three types of data. Most of the available uniqueness, stability, and reconstruction results concern only a single branch on which the forward problem is uniquely solvable. Many of them rely on linearization around the trivial solution, while practical applications often require large data to take advantage of nonlinear effects. We discuss some possible directions of future research in this area. The focus of this review is personal perspectives, not an exhaustive list of the literature.

\end{abstract}





\section{Introduction}
\label{SEC:Intro}
 
In an inverse problem for a partial differential equation (PDE), we seek to determine an unknown coefficient, boundary condition, or initial condition from indirect measurements of solutions. For example, in the Calder\'on problem of electrical impedance tomography~\cite{Calderon-SBdM80}, the objective is to reconstruct the conductivity $\gamma(x)$ in the equation
\begin{equation}\label{EQ:Conductivity}
    -\nabla\cdot(\gamma\nabla u)=0\text{ in }\Omega, \qquad u=g\text{ on }\partial\Omega,
\end{equation}
where $\Omega \subset \bbR^n$ is a bounded domain with smooth boundary, from data encoded in the Dirichlet-to-Neumann (DtN) map
\begin{equation}\label{EQ:DtN}
    g \mapsto \Lambda_\gamma g:=\gamma\,\partial_\nu u|_{\partial\Omega}\,.
\end{equation}
For a fixed conductivity $\gamma$ that is bounded and uniformly positive, it follows from the Lax-Milgram theorem that we have a unique solution $u\in H^1(\Omega)$ for each $g\in H^{1/2}(\partial\Omega)$. The map $\Lambda_\gamma:H^{1/2}(\partial\Omega)\to H^{-1/2}(\partial\Omega)$ is therefore linear and bounded. Integrating by parts, we obtain the identity
\begin{equation}\label{EQ:Calderon-Form}
  \langle \Lambda_\gamma g_1, g_2\rangle = \int_\Omega \gamma\,\nabla u_1\cdot\nabla u_2\,dx,
\end{equation}
where $u_1$ and $u_2$ are solutions corresponding to $g_1$ and $g_2$, respectively.

Note that the right-hand side of~\eqref{EQ:Calderon-Form} involves products of gradients. For smooth positive $\gamma$, we make the change of variable $w=\gamma^{1/2}u$ to obtain the Schr\"odinger equation $(-\Delta+q)w=0$ with $q=\gamma^{-1/2}\Delta\gamma^{1/2}$. Once we determine the boundary values needed for this change of variable, the equality of the conductivity maps implies that of the Schr\"odinger Cauchy data, and we can then integrate $q_1-q_2$ against products of solutions of the two Schr\"odinger equations. Sylvester and Uhlmann construct complex geometrical optics solutions with leading terms $e^{\zeta\cdot x}$, $\zeta\cdot\zeta=0$, and use them to determine $q$, and hence $\gamma$, in dimension $n\ge3$~\cite{SyUh-AM87}. We refer interested readers to~\cite{Isakov-Book06,Uhlmann-IP09} for reviews of this and related inverse problems.

It is important to note that the map $g\mapsto\Lambda_\gamma g$ in~\eqref{EQ:DtN} is linear for fixed $\gamma$ by the linearity of~\eqref{EQ:Conductivity}, while for the inverse problem we are interested in the map $\gamma\mapsto\Lambda_\gamma$, which is nonlinear in $\gamma$.

Inverse problems for nonlinear PDEs arise in many applications. For instance, nonlinear optical effects are used in photoacoustic tomography to image target proteins in tissue~\cite{BaReZh-JBO18,ReZh-SIAM18}, and nonlinearity can improve the convergence of the inverse Born series in inverse scattering~\cite{DeMoSc-IP24}. The effect of nonlinearity on security has also been studied in nonlinear optical encryption~\cite{ChChReSo-FAM26}. In other applications, the physics requires a nonlinear model even though the quantity we want to reconstruct enters a different part of the model~\cite{BuEnMa-Pro02,ChGaRe-JCP11}.

Let us now consider the problem of reconstructing the coefficient $a(x)$ in the semilinear elliptic equation
\begin{equation}\label{EQ:Conductivity Nonl}
  -\Delta u + a(x)f(u)=0\text{ in }\Omega,\qquad u=g\text{ on }\partial\Omega,
\end{equation}
from the DtN map
\begin{equation}\label{EQ:DtN Nonl}
    g \mapsto \Lambda_a g:=\partial_\nu u|_{\partial\Omega}\,,
\end{equation}
for solutions on the small-data branch with $f$ prescribed.

The difference between the inverse problems~\eqref{EQ:Conductivity}-\eqref{EQ:DtN} and~\eqref{EQ:Conductivity Nonl}-\eqref{EQ:DtN Nonl} is that the DtN map~\eqref{EQ:DtN Nonl} can now be \emph{nonlinear} even for a fixed nonzero coefficient $a(x)$. Let us see what we obtain by \emph{linearizing} this map around $u\equiv 0$. We take the multi-parameter boundary datum
\[
    g=\eps_1g_1+\eps_2g_2+\cdots+\eps_N g_N
\]
and let $u(x;\eps)$ ($\eps=(\eps_1,\dots,\eps_N)$) be the corresponding small-data solution. Assume that $f$ has the properties
\begin{equation}
    f(0)=0, \quad f'(0)=0, \quad \mbox{and}\quad f(u)=\sum_{k\ge2}\frac{c_k}{k!}u^k\,.
\end{equation}
Differentiating the solution $u(x;\eps)$ with respect to $\eps_j$ at $\eps=0$, we find that $v_j:=\partial_{\eps_j}u|_{\eps=0}$ solves
\begin{equation}
    -\Delta v_j=0\text{ in }\Omega,\qquad v_j=g_j\text{ on }\partial\Omega\,.
\end{equation}
The second-order mixed derivative
$w:=\partial_{\eps_1}\partial_{\eps_2}u|_{\eps=0}$ satisfies
\begin{equation}\label{EQ:2nd Order Lin}
  -\Delta w = -\,c_2\,a(x)\,v_1 v_2 \quad\text{in }\Omega,\qquad w=0 \text{ on }\partial\Omega\,.
\end{equation}
We now multiply the equation for $w$ by a harmonic test function $v_3$ with boundary value $g_3$ and integrate by parts to obtain
\begin{equation}\label{EQ:Bilinear ID}
  c_2\int_\Omega a(x)\,v_1(x)\,v_2(x)\,v_3(x)\,dx
  = \big\langle D^2\Lambda_a(0)[g_1,g_2],\,g_3\big\rangle\,.
\end{equation}
Here $D^2\Lambda_a(0)$ is the second derivative of $\Lambda_a$ at $g=0$. When $c_2\ne0$, we can determine $a$ because the linear span of the products $v_1v_2v_3$ is dense in $L^1(\Omega)$ for $n\ge2$. If the first nonzero coefficient is $c_k$ with $k>2$, the first identity involving $a$ is obtained by taking $k$ derivatives, and the integral then contains $k+1$ harmonic factors. We refer to~\cite{CaNaVa-AML19,FeOk-JDE20,KrUh-MRL20,LaLi-PAMS19,LaLiLiSa-JMPA21} and the references therein for related linearization arguments.

Note that we linearize the forward problem~\eqref{EQ:Conductivity Nonl} at $g=0$, where $u\equiv0$, but the coefficient $a(x)$ itself does not have to be small. 

\subsection{Challenges caused by forward nonlinearity}
\label{SUBSEC:Challenges}

We have made two assumptions in the above discussion. (i) For each admissible boundary datum \mbox{$g$}, the forward problem has a \emph{unique} solution on the branch we use. Thus \mbox{$g\mapsto \Lambda_\gamma g$} (resp.\ \mbox{$g\mapsto\Lambda_a g$}) is single-valued, and we can study the injectivity and inversion of \mbox{$\gamma \mapsto\Lambda_\gamma$} (resp.\ \mbox{$a\mapsto \Lambda_a$}). (ii) We can \emph{choose} the solutions we want to use by prescribing their boundary values on that branch.

For linear elliptic equations such as~\mbox{\eqref{EQ:Conductivity}}, uniqueness is ensured by the Lax-Milgram theorem or, away from eigenvalues, the Fredholm alternative. For some nonlinear equations, uniqueness can be established by the theory of monotone operators. When uniqueness holds, the forward map is then single-valued, and one can in principle use complex geometrical optics, Carleman estimates, the boundary control method, or quantitative unique continuation to study the inverse problem.

As we will see in Sections~\mbox{\ref{SUBSEC:Semilinear}}--\mbox{\ref{SUBSEC:NL Wave}}, many nonlinear PDEs admit \emph{several} solutions for the same boundary or initial datum, and we thus have a \emph{set} of possible states for each input. However, in practice, we may observe only some of these states. What we can reconstruct depends on which ones we observe. Moreover, to observe a nonlinear effect, we often need a strong source \mbox{$g$} to generate a sufficiently large field \mbox{$u$}, in which case we may lack the small-data measurements needed to linearize around \mbox{$u\equiv 0$}.
  
\subsection{Different routes to handle forward non-uniqueness}
\label{SUBSEC:Routes}

Let us mention a few ways of dealing with non-uniqueness in the forward problem.

In inverse design for conservation laws and Hamilton-Jacobi equations, we first determine whether the prescribed final profile is attainable. If so, we seek its pre-image, that is, all the initial data leading to this profile~\cite{AnMa-SIAM98,EsZu-SIAM20,LiZu-IEEE22}. In bifurcation theory, solution diagrams describe how solutions depend on a parameter~\cite{Healey-SIAM88,GoSc-Book85}, and one can in turn use these diagrams as data to reconstruct model parameters~\cite{Kamimura-ASNSP11,Shibata-EJDE09}.

For large boundary data, we refer to the early work of Isakov~\cite{Isakov-ARMA93}, Isakov and Sylvester~\cite{IsSy-CPAM94}, Isakov and Nachman~\cite{IsNa-TAMS95}, Sun~\cite{Sun-MZ96}, and Sun and Uhlmann~\cite{SuUh-AJM97}. In these works, uniqueness for the forward problem follows from monotonicity in the semilinear case and from the structure of the equation in the quasilinear case, so that we can study the nonlinearity at different values of the solution by varying the data. Imanuvilov and Yamamoto~\cite{ImYa-JIIP13} use Cauchy data sets for a two-dimensional semilinear equation without assuming uniqueness for the Dirichlet problem. Johansson, Nurminen, and Salo~\cite{JoNuSa-TLMS26} recover the nonlinearity up to a gauge from Cauchy data near a fixed solution. To our knowledge, these are among the early results formulated for set-valued elliptic data.

In much of the recent work on nonlinear elliptic and hyperbolic inverse problems, multiplicity is \emph{avoided} by considering small data. Higher-order linearization~\cite{FeOk-JDE20,KrUh-MRL20,KrUh-PAMS20,KuLaUh-IM18,LaLiLiSa-JMPA21,LaLiLiSa-RMI21} uses the branch on which the solution is unique near zero. In principle, one can also linearize around a nontrivial solution. The difficulty, however, is to construct such a solution without knowing the very coefficient we are interested in reconstructing; see~\cite{ReSoWaZh-IP24} for a case where this can be done. Note that only a single branch is used in either case.

The rest of the paper is organized as follows. In Section~\ref{SEC:Framework} we introduce the solution set $\cS(a,g)$ in~\eqref{EQ:Sol Set} and describe three types of data. We then review in Section~\ref{SEC:IP-Nonlinear-PDE} inverse problems for seven classes of nonlinear PDEs, where we discuss multiplicity, the data and unknowns, and results on uniqueness, stability and reconstruction.  Open questions are discussed in Section~\ref{SEC:Future}. 

\section{Nonlinearity and set-valued data}
\label{SEC:Framework}

We first introduce some notation for the forward solution set. We then describe three types of measurements and
formulate the corresponding inverse problems. This formulation will be used in Sections~\ref{SUBSEC:Semilinear}--\ref{SUBSEC:NL Wave} to discuss uniqueness, stability, and reconstruction.
 
\subsection{Forward problem with multiple solutions}

Let us consider an abstract boundary value problem
\begin{equation}
  \mathcal{L}(a; u) = 0 \text{ in } \Omega, \qquad \mathcal{B} u = g \text{ on } \partial\Omega,
\end{equation}
where $a\in\cA$ is the unknown coefficient, which may be a function, a tensor, or a nonlinearity $f(u)$. Here $\cA$ is the admissible class and $\mathcal B$ is a trace operator. We call $g$ the datum, or the input, of the forward problem, and also the control when $g$ can be chosen in an experiment. We define
\begin{equation}\label{EQ:Sol Set}
  \cS(a, g) := \bigl\{u \in X : \mathcal{L}(a; u) = 0,\ \mathcal{B} u = g \bigr\}
\end{equation}
as the set of solutions in the state space $X$. In the usual formulation of the inverse problem, we assume that $|\cS(a,g)|=1$ for every admissible $g$. We have multiplicity at $g$ if
\begin{equation}\label{EQ:Multiplicity}
  |\cS(a,g)| \geq 2.
\end{equation} 

Let us distinguish two cases. In the first case, a given input can produce several solutions, as in~\eqref{EQ:Multiplicity}. In the second case, different inputs can give the same measurement even when the solution is unique. This is the situation, for instance, in inverse design for conservation laws and Hamilton-Jacobi equations, where we seek the full pre-image of a final profile under the entropy or viscosity solution operator~\cite{AnMa-SIAM98,EsZu-SIAM20,LiZu-IEEE22}. We consider the first case below and return to the second in Section~\ref{SUBSEC:Cons Law}.

\subsection{Three notions of ``data''}
 
For a given input $g$ with $\cS(a,g)\ne\emptyset$, two different solutions may give the same measurement. We distinguish three cases according to the responses we observe.

\begin{enumerate}[label=(D\arabic*),leftmargin=*]
  \item \textbf{Set-valued data.} We have access to the entire graph
  \[
    \cC(a) := \bigl\{(g, h) : g\in\cG,\  \exists\, u \in \cS(a, g) \text{ with } \cM u = h \bigr\}. 
  \]
  We call $\cC(a)$ the Cauchy graph. Here $\cM$ is the measurement operator and $\cG$ is the class of inputs $g$. For instance, when $\mathcal B$ is the Dirichlet trace, we can take $\cM$ to be the Neumann trace. For each $g$ we measure the set $\{\cM u:u\in\cS(a,g)\}$ of all distinct responses, that is, the fiber $\cC(a)|_g=\{h:(g,h)\in\cC(a)\}$. Thus $\cC(a)$ is the graph of the relation associating to $g$ this fiber. We use $\Lambda$ for a single-valued DtN map as in Section~\ref{SEC:Intro}. We are interested in the injectivity of $a\mapsto\cC(a)$ when we know the entire fiber for each $g$.
  
  \item \textbf{Branch-selected data.} Suppose that we use a given rule to select one solution $u_a^*(g)\in\cS(a,g)$ for each $g$. Examples include energy minimization (together with a rule for choosing among the minimizers if there are several of them), entropy or viscosity selection, and continuation along a prescribed path to a stable state. We then have the map $R_a^*(g):=\cM u_a^*(g)$, a DtN map for Dirichlet input and Neumann or conormal output. The inverse problem is to determine whether $R_{a_1}^*=R_{a_2}^*$ implies $a_1=a_2$ for the given selection rule. Note that the branch selected by the rule may depend on $a$.
  
  \item \textbf{Hidden-branch data.} In practice, we may measure $h=\cM u$ for one solution in $\cS(a,g)$ without knowing its branch. If we repeat the experiment with the same input, we may observe a different solution. Under a stochastic selection rule, we sample a distribution supported on $\cC(a)|_g$. For finitely many possible responses, the problem is thus related to the identification of finite mixtures~\cite{Teicher-AMS63}. Less is known here than in (D1) and (D2).
\end{enumerate}

\begin{figure}[!htb]
\centering
\begin{tikzpicture}[x=5cm,y=1.25cm,>=stealth,font=\small]
  \fill[gray!12] (1,0) rectangle (2,5);
  \node[gray!80!black,font=\scriptsize,anchor=north] at (1.5,4.95) {three coexisting states};
  \draw[->] (0.3,0) -- (2.75,0) node[below left] {data amplitude $\|g\|$};
  \draw[->] (0.3,0) -- (0.3,5.2) node[above right] {response $\cM u$};
  \draw[gray!60,thick,->] (2,1.5) -- (2,4.45) node[pos=0.3,right,font=\scriptsize,black!60] {jump up};
  \draw[gray!60,thick,->] (1,3.5) -- (1,0.55) node[pos=0.55,left,font=\scriptsize,black!60] {jump down};
  \draw[very thick,blue!70!black,domain=-2.2:-1,samples=40,smooth,variable=\r]
      plot ({(\r*\r*\r-3*\r)/4+1.5},{\r+2.5});
  \draw[very thick,blue!70!black,dashed,domain=-1:1,samples=40,smooth,variable=\r]
      plot ({(\r*\r*\r-3*\r)/4+1.5},{\r+2.5});
  \draw[very thick,blue!70!black,domain=1:2.2,samples=40,smooth,variable=\r]
      plot ({(\r*\r*\r-3*\r)/4+1.5},{\r+2.5});
  \filldraw[fill=white,draw=blue!70!black,thick] (2,1.5) circle (2pt) node[below right,font=\scriptsize,black] {fold};
  \filldraw[fill=white,draw=blue!70!black,thick] (1,3.5) circle (2pt) node[above left,font=\scriptsize,black] {fold};
  \node[font=\scriptsize,anchor=north] at (1.05,0.33) {lower branch (stable)};
  \node[font=\scriptsize,anchor=east,align=right] at (0.93,3.0) {middle branch\\ (unstable)};
  \node[font=\scriptsize,anchor=north west] at (2.1,4.4) {upper branch (stable)};
  \draw[dotted,thick,proofguide] (1.5,0) node[below,font=\scriptsize] {$\|\wt g\|$} -- (1.5,4.56);
  \fill[red!80!black] (1.5,0.768) circle (2.2pt);
  \fill[red!80!black] (1.5,2.5) circle (2.2pt);
  \fill[red!80!black] (1.5,4.232) circle (2.2pt);
  \draw[decorate,decoration={brace,amplitude=5pt},thick] (1.57,0.7) -- (1.57,4.3)
      node[pos=0.75,right=9pt,font=\scriptsize,align=left] {(D1): the\\ whole fiber\\ over $\wt g$};
  \draw[->,thick] (2.3,0.4) node[right,font=\scriptsize,align=left] {(D2): one branch,\\ chosen by a rule} -- (1.56,0.72);
  \node[font=\scriptsize,align=right,anchor=east] at (1.47,2.0) {(D3): one of\\ the three,\\ label unknown};
\end{tikzpicture}
\caption{Three measurement types on a fold diagram. The arrows indicate the assumed jumps in slow upward and downward sweeps.}
\label{FIG:Data}
\end{figure}
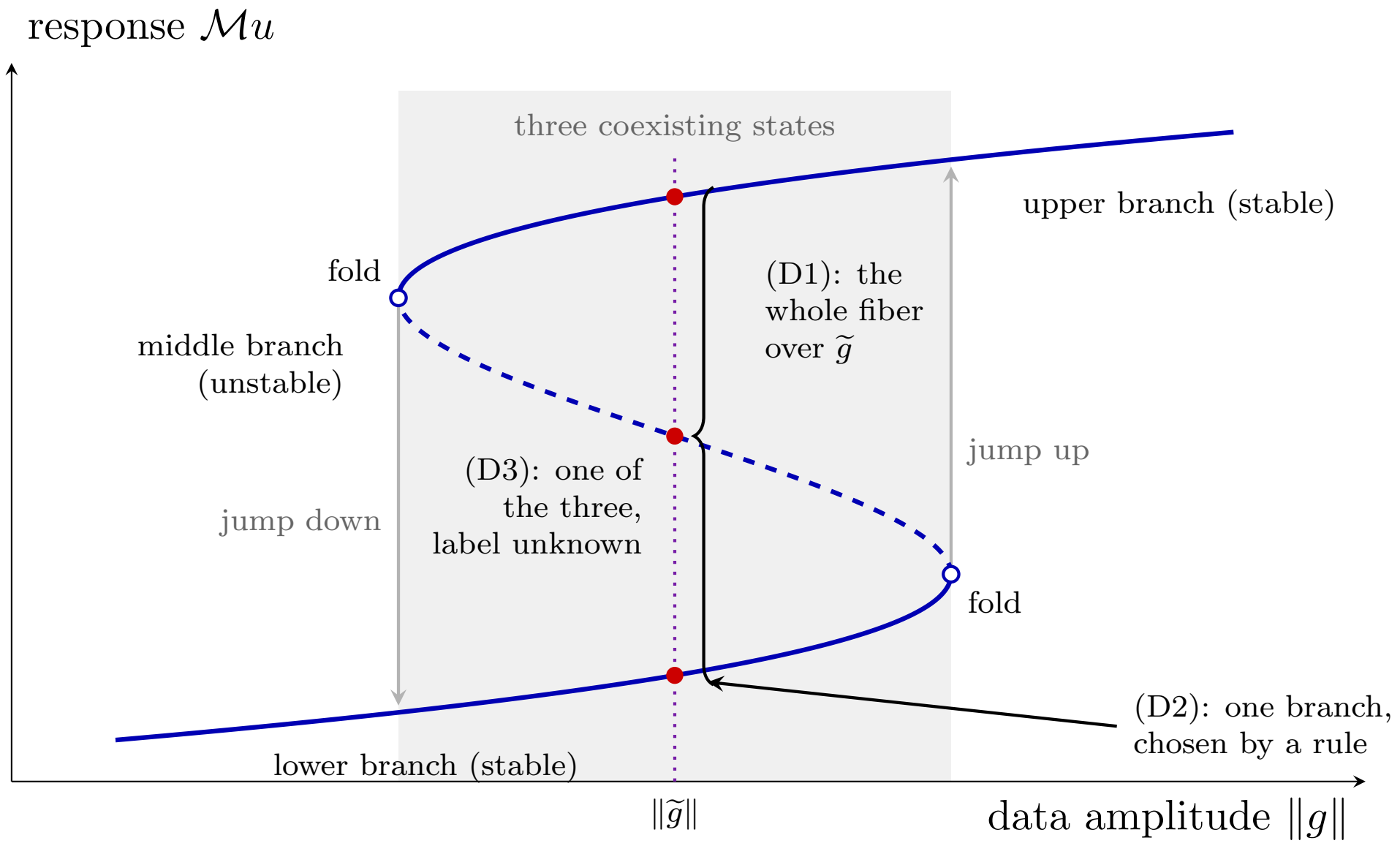
The three types of measurements are illustrated in Figure~\ref{FIG:Data}. Shown is the scalar response $\cM u$ versus $\|g\|$ along a fixed ray $g=tg_0$, $t\ge0$. There are three distinct states strictly between the two folds, and two at each fold. We assume that the outer branches are stable and the dashed branch is unstable. The dotted line marks a fixed input $\wt g$ between the two folds. At this $\wt g$, (D1) gives all three responses, (D2) gives the response on the selected branch (which we select here to be the lower one), and (D3) gives one response with the branch unspecified.
\medskip

\noindent{\bf History dependence.} In the above example we can reach either of the two stable states for the same input. Therefore, to specify the selection rule in (D2), we have to prescribe the initial state and the path $t\mapsto g(t)$ up to the observation time. The response can then be described by a hysteresis operator~\cite{KrPo-Book89,Visintin-Book94,BrSp-Book96}. In classical hysteresis identification, one reconstructs this operator from measured loops, for instance, the Preisach measure from first-order reversal curves~\cite{Mayergoyz-Book91}. In [O3] of Section~\ref{SEC:Future} we are interested in using such measurements to reconstruct a coefficient in the underlying boundary value problem.

\medskip
\noindent{\bf How (D1) data are acquired in practice.} Let us increase the amplitude $\|g\|$ slowly along a fixed ray $g=tg_0$, $t\ge0$, and then decrease it. In Figure~\ref{FIG:Data}, the solution follows the lower branch up to the fold, where it jumps to the upper branch. When we decrease the amplitude, it stays on the upper branch until it jumps back at the other fold. We therefore miss the unstable branch altogether. In some cases, one can measure a state on this branch by control-based continuation, where the feedback is adjusted to vanish at the stabilized state so that this state is also a solution of the uncontrolled problem~\cite{SiKr-ND08,SiGoNeWaKr-PRL08}. In numerical computations, we can follow a branch through a fold by pseudo-arclength continuation~\cite{Keller-ABT77,AlGe-Book03}, and look for other solutions, for instance on disconnected components, by using different initial guesses or deflation~\cite{FaBiFu-SIAM15}. Note that none of these procedures alone guarantees that we obtain the entire graph.

\medskip
\noindent{\bf Connection between (D3) and (D1).} Let us now see to what extent we can obtain the data in (D1) by repeating an experiment of type (D3) for a fixed $g$. We assume that for every $a\in\cA$ and every $g\in\cG$ the fiber at $g$ is a nonempty finite set of the form
\[
  \{\cM u:\ u\in\cS(a,g)\}=\{h_1,\dots,h_m\},
\]
where the responses $h_j=h_j(a,g)$, $1\le j\le m$, are distinct and $m=m(a,g)$. Assume that in the experiment we observe only the responses $h_j$ with $j$ in a nonempty set $J(a,g)\subset\{1,\dots,m\}$, and that each of these responses can occur. We call
\[
  \cV(a,g):=\{h_j:\ j\in J(a,g)\}\qquad\mbox{and}\qquad \cC_J(a):=\{(g,h):\ g\in\cG,\ h\in\cV(a,g)\}
\]
the visited support at $g$ and the visited graph, respectively. It is clear that $\cC_J(a)\subset\cC(a)$. In an experiment at $g$, we observe the response $h_j$, $j\in J(a,g)$, with probability $w_j>0$, that is, the observation is a random variable with the law
\[
  \mu=\sum_{j\in J(a,g)}w_j\,\delta_{h_j},\qquad w_j>0,\qquad \sum_{j\in J(a,g)}w_j=1,
\]
where $\delta_h$ is the Dirac measure at $h$. We call a probability measure of this form a sampling law at $(a,g)$. We assume that repeated experiments at the same $g$ are independent and that the weights $w_j$ are unknown.
\begin{proposition}\label{PROP:D3toD1}
(i) Let $a\in\cA$ and $g\in\cG$. Let $H_1,H_2,\dots$ be independent random variables with the same sampling law $\mu$ at $(a,g)$, and let $S_N:=\{H_1,\dots,H_N\}$ be the set of the values observed in the first $N$ experiments. Then, with $w_*:=\min_{j\in J(a,g)}w_j$, we have
\[
  \bbP\big(S_N\neq\cV(a,g)\big)\le\sum_{j\in J(a,g)}(1-w_j)^N\le|J(a,g)|\,(1-w_*)^N\qquad\mbox{for all } N\ge1.
\]
With probability one, there exists $N_0$ such that $S_N=\cV(a,g)$ for all $N\ge N_0$.

(ii) Assume that all positive weights on the visited support are admissible at each $g$ and that there are no constraints relating the weights at different inputs. For $a\in\cA$, let $\cP(a)$ be the set of all families $(\mu_g)_{g\in\cG}$ such that $\mu_g$ is a sampling law at $(a,g)$ for every $g\in\cG$. Let $a_1,a_2\in\cA$. If $\cC_J(a_1)=\cC_J(a_2)$, then $\cP(a_1)=\cP(a_2)$. If $\cC_J(a_1)\neq\cC_J(a_2)$, then $\cP(a_1)\cap\cP(a_2)=\emptyset$. Consequently, the sampling laws determine $a$, in the sense that $\cP(a_1)\cap\cP(a_2)=\emptyset$ whenever $a_1\neq a_2$, if and only if the map $a\mapsto\cC_J(a)$ is injective on $\cA$.
\end{proposition}
\begin{proof}
(i) This is the coupon collector problem with unequal probabilities~\cite{FlGaTh-DAM92,Schelling-AMM54}. For fixed $g$, the probability of missing $h_j$ in $N$ independent trials is $(1-w_j)^N$. The two bounds follow from the union bound and $w_j\ge w_*$. The events of missing at least one response decrease and their probabilities tend to zero. This proves (i).

(ii) Since all positive weights are admissible, the sampling laws at $g$ are precisely the probability measures with support $\cV(a,g)$. Two such families coincide if the supports agree and are disjoint otherwise. Taking the product over all inputs proves (ii).
\end{proof}
For fixed $g$ we thus recover the visited support with probability one. The probability of missing at least one response in this support is between $(1-w_*)^N$ and $|J(a,g)|e^{-Nw_*}$. In practice, however, (i) does not tell us how many experiments suffice uniformly in $g$. If every response has positive probability, $\cC_J(a)=\cC(a)$ and by (ii) we have the same identifiability as in (D1). Note that in (ii) we allow all positive weights. If we know the selection rule, the weights may themselves contain information on the coefficient. In Proposition~\ref{PROP:CI}, for instance, the two stable constant states have values $\{-1,1\}$ independent of $a$, while the probabilities of observing these states may depend on $a$. For finite-dimensional responses with independent centered additive Gaussian noise, we can still recover the atoms and weights from the law of the observations by identifiability of finite normal mixtures~\cite{Teicher-AMS63,YaSp-AMS68}.

\subsection{Well-posedness notions for set-valued data}\label{SUBSEC:Wellposedness}

Let us first consider data of type (D1), where we use the Hausdorff distance to compare two Cauchy graphs. When $\cC(a)$ is a nonempty closed subset of a fixed bounded metric space $(\cD,\rho)$ of Cauchy pairs, we set
\begin{equation}\label{EQ:Hausdorff}
  \Haus\big(\cC(a_1),\cC(a_2)\big)
   = \max\Big\{\,\sup_{p\in\cC(a_1)}\ \inf_{q\in\cC(a_2)}\rho(p,q),\quad
                \sup_{q\in\cC(a_2)}\ \inf_{p\in\cC(a_1)}\rho(p,q)\,\Big\}.
\end{equation}
We can now formulate the three standard questions in inverse problems as follows.
\begin{itemize}[leftmargin=*]
  \item \emph{Uniqueness:} $\cC(a_1)=\cC(a_2)\Rightarrow a_1=a_2$.
  \item \emph{Stability:} $\|a_1-a_2\|\le \omega\big(\Haus(\cC(a_1),\cC(a_2))\big)$
  for a modulus of continuity $\omega$, on a compact admissible class.
  \item \emph{Reconstruction:} a constructive map from $\cC(a)$ (or a finite
  approximation of it) back to $a$.
\end{itemize}
The number of branches can change as $a$ varies in $\cA$, and we call the set of coefficients at which this happens the discriminant set. To study stability, we thus have to either take this change into account or restrict the class of admissible coefficients. We will discuss this question further in [O4] of Section~\ref{SEC:Future}.

Suppose that $\cA_0\subset\cA$ is compact and $a\mapsto\cC(a)$ is continuous and injective on $\cA_0$, with values in the nonempty closed subsets of a bounded class of Cauchy pairs equipped with $\Haus$. By compactness, the inverse is uniformly continuous, and the question is to estimate its modulus of continuity~\cite{Alessandrini-AA88,Mandache-IP01}.

For a homogeneous linear equation, the Cauchy data form a subspace, and the Hausdorff distance induced by the norm is infinite for two distinct closed subspaces. In this case, one can take the two suprema in~\eqref{EQ:Hausdorff} over unit vectors in the respective subspaces. Alessandrini, de Hoop, Gaburro, and Sincich~\cite{AlDeGaSi-AA18} use a one-sided version of this distance to prove Lipschitz stability for a piecewise affine Schr\"odinger potential on a given partition in dimension $n\ge3$. Their result allows zero to be a Dirichlet eigenvalue.

Note that a change in the number of branches does not necessarily lead to a discontinuity of the forward map. At a pitchfork, for instance, new branches emerge continuously from an existing one. This is the case in Proposition~\ref{PROP:CI}, where $\pm\alpha_j(a)$ emerge from $0$ as $a$ crosses $(j\pi)^2$. For a smoothly varying family with nondegenerate folds, the graph deforms continuously near each fold. In some cases, the measured responses on a new branch are separated by a positive distance from the original graph of Cauchy pairs, such as in~\cite{GoSc-Book85}. In such cases, the distance is a lower bound for $\Haus(\cC(a_1),\cC(a_2))$ on opposite sides of the transition, even though the one-sided excess $\sup_{p\in\cC(a_1)}\inf_{q\in\cC(a_2)}\rho(p,q)$ can still tend to zero when the first graph has fewer branches. Note also that continuity of the forward map and stability of the inverse are two different issues, and two distinct branches may have the same image under $\cM$.

There are other notions of convergence for set-valued maps~\cite{AuFr-Book90,RoWe-Book98,DoRo-Book14}. For example, Painlev\'e-Kuratowski convergence does not require bounded graphs and is unaffected by components that escape to infinity. For (D2) or (D3), we observe one response $h$ at a given $g$. In (D3), if all responses are admissible, we can ask for metric regularity of $a\rightrightarrows\cC(a)|_g$, or equivalently the Aubin property of $h\rightrightarrows\{a\in\cA:(g,h)\in\cC(a)\}$. The corresponding local estimate bounds the distance from $a$ to the coefficients compatible with $h$ by the distance from $h$ to the fiber at $a$. If the protocol restricts the responses, we use the visited support as the fiber. For (D2), we use the selected map $a\mapsto R_a^*(g)$. To our knowledge, these questions have not been studied for the Cauchy graphs of the models in Section~\ref{SEC:IP-Nonlinear-PDE}.

\section{Inverse problems for nonlinear PDEs}
\label{SEC:IP-Nonlinear-PDE}

We now consider seven classes of nonlinear PDEs. For each class we discuss how multiple solutions arise, what we can measure and what we can reconstruct. While we used $g$ for a boundary datum in Section~\ref{SEC:Framework}, it can also be a continuation parameter, an initial state or a source below. As before, we use $\cM$ for the measurement operator. 

\subsection{Nonlinear elliptic equations}
\label{SUBSEC:Semilinear}

We first consider the quasilinear elliptic equation
\begin{equation}\label{EQ:Nonlinear Elliptic}
  -\nabla\cdot(\sigma(x,u)\nabla u) + a(x)f(u) = 0 \text{ in } \Omega, \qquad u = g \text{ on } \partial\Omega,
\end{equation}
where $\sigma(x,u)>0$ and $f\in C^\infty(\bbR)$. We are interested in reconstructing $a$. Let us first look at the issue of uniqueness for the forward problem. If $\sigma$ is uniformly elliptic and independent of $u$, and $u\mapsto a(x)f(u)$ is nondecreasing, we obtain uniqueness by testing the difference equation with the difference of the solutions.

For a nonmonotone reaction, let us take $\sigma\equiv1$, $f(u)=u^3-u$, $a>0$ constant, and homogeneous Dirichlet data. Multiplying the equation by $u$ and integrating by parts, we obtain $\int_\Omega |\nabla u|^2+a\int_\Omega u^4=a\int_\Omega u^2$. By the Poincar\'e inequality, $u=0$ if $a\le\mu_1$, where $\mu_1$ is the first Dirichlet eigenvalue of $-\Delta$. If $a>\mu_1$, the Allen-Cahn energy is negative on small nonzero multiples of a first eigenfunction, and thus has a nonzero minimizer together with its negative. In Ambrosetti-Prodi problems, one obtains multiple solutions on one side of a fold under appropriate convexity and spectral hypotheses~\cite{AmPr-AMPA72,Nirenberg-Book01}.

When $a\equiv0$, equation~\eqref{EQ:Nonlinear Elliptic} describes a conductivity that depends on the state $u$. This occurs, for example, if $u$ is the temperature in a thermistor or a concentration in an electrochemical model. A conductivity depending on $|\nabla u|$ instead leads to a different quasilinear model, for example the $p$-Laplacian. For the state-dependent conductivity problem with $a\equiv0$, assume that the solutions are classical up to the boundary and $\sigma$ is uniformly elliptic with bounded continuous $\partial_u\sigma$ on the range of the solutions. The difference $w=u_1-u_2$ of two solutions with the same boundary value satisfies $\nabla\cdot(\sigma(x,u_1)\nabla w+w\,b)=0$ in $\Omega$ and $w=0$ on $\partial\Omega$, where $b=\nabla u_2\int_0^1\partial_u\sigma(x,u_2+tw)\,dt$ is bounded. Since the adjoint has no zeroth-order term, the maximum principle for the adjoint and the Fredholm alternative give $w=0$; see also the comparison principles in~\cite[Chapter~10]{GiTr-Book00}. Therefore, the reaction term $af(u)$ is needed for multiplicity in this model.

For fixed \mbox{$\sigma>0$} and \mbox{$a>0$}, the term \mbox{$f(u)$} also appears in models of nonlinear optical absorption for biomedical imaging~\mbox{\cite{KrLiReScZh-SIAM23,LaReZh-SIAM22,ReZh-SIAM18,ReZh-SIAM26}}. In the related inverse problem studied in~\cite{BaRe-CM11}, the state equation is linear and the internal measurement is quadratic in $u$.

\subsubsection{The Cauchy graph as data}

For a prescribed $\sigma$, we take the conormal flux $\sigma(x,g)\partial_\nu u$ as our measurement in (D1). For an admissible class $\cG$ of Dirichlet data, we thus have
\[
  {\cC(a)
  :=\bigl\{(g,\sigma(x,g)\partial_\nu u|_{\partial\Omega})
         :g\in\cG,\ u\in\cS(a,g)\bigr\}
  \subset H^{1/2}(\partial\Omega)\times H^{-1/2}(\partial\Omega).}
\]
For weak solutions, the conormal trace is defined by Green's identity. When $\sigma\equiv1$, the flux is simply the normal derivative, and when the Dirichlet problem is uniquely solvable, $\cC(a)$ is just the graph of the DtN map. We consider the following inverse problem.
\begin{invproblem} 
Does $\cC(a_1) = \cC(a_2)$ imply $a_1 = a_2$?
\end{invproblem}
Let us review a few cases where this question has been studied.

\subsubsection{Higher-order linearization on the small-data branch}

For small data, we can extend the calculation in~\mbox{\eqref{EQ:2nd Order Lin}}--\mbox{\eqref{EQ:Bilinear ID}} to higher orders; see, for instance,~\mbox{\cite{KuLaUh-IM18,FeOk-JDE20,LaLiLiSa-JMPA21,LaLiLiSa-RMI21,KrUh-MRL20,KrUh-PAMS20}}. We take \mbox{$\sigma\equiv1$} and assume that \mbox{$f(0)=f'(0)=0$} as in Section~\mbox{\ref{SEC:Intro}}, so that we have \mbox{$-\Delta u+a(x)f(u)=0$} and the first-order profiles are harmonic. Let $u(x;\eps)\in\cS(a,g)$ be the small-data solution on the branch near $u\equiv0$. We denote its mixed derivatives at $\eps=0$ by
\begin{equation}
  v_{j_1 \cdots j_m}(x) := \frac{\partial^m u}{\partial \eps_{j_1} \cdots \partial \eps_{j_m}}\bigg|_{\eps = 0}.
\end{equation}
The profiles \mbox{$v_j$} have boundary values \mbox{$g_j$}, and we obtain~\mbox{\eqref{EQ:Bilinear ID}} by taking the second derivative. At order \mbox{$m$}, the source is a polynomial in the lower-order profiles with coefficients involving \mbox{$c_2,\dots,c_m$}. For \mbox{$f(u)=u^k/k!$}, we test the equation at order \mbox{$k$} against \mbox{$v_{j_{k+1}}$} and integrate by parts to obtain 
\begin{equation}\label{EQ:kth-ID}
  \int_\Omega a(x)\, v_{j_1}(x)\, v_{j_2}(x) \cdots v_{j_k}(x) \, v_{j_{k+1}}(x) \, dx
   = \Big\langle D^k\Lambda_a(0)[g_{j_1},\dots,g_{j_k}],\,g_{j_{k+1}}\Big\rangle,
\end{equation} 
where $v_j|_{\partial\Omega}=g_j$. For $f(u)=u^k$, we have an additional factor $k!$ on the left-hand side. We then have the following uniqueness result.
\begin{theorem}[Informally adapted from~\cite{LaLiLiSa-JMPA21}]\label{THM:LLLS}
Let $\Omega\subset\bbR^n$ be smooth and bounded with $n\ge2$. Let $f(u) = u^k$ for an integer $k\ge2$, $\sigma\equiv1$, and $a \in C^\infty(\overline\Omega)$. The
\emph{small-data} DtN map of \eqref{EQ:Nonlinear Elliptic}, defined on
$\{g : \|g\|_{C^{2,\alpha}(\partial\Omega)} < \delta\}$ for fixed $0<\alpha<1$ and some $\delta>0$,
determines $a$ uniquely.
\end{theorem}

To see why this is the case, suppose that $a_1$ and $a_2$ give the same data. Subtracting the identities~\eqref{EQ:kth-ID}, we obtain a vanishing integral involving $a_1-a_2$. By multilinearity, we can use complex boundary data. We can therefore take two harmonic exponentials whose product is a given Fourier mode and set the remaining factors equal to $1$. Thus the products $v_{j_1}\cdots v_{j_{k+1}}$ span a dense subspace of $L^1(\Omega)$, and we conclude that $a_1=a_2$. The Euclidean result in~\cite{LaLiLiSa-JMPA21} is stated for $k=2$ without a sign condition on $a$, but the same argument works for $k\ge2$.

The extra factors due to the nonlinearity allow us to treat partial-data problems for which the corresponding linear problem was open at the time~\cite{KrUh-MRL20,KrUh-PAMS20}. For the linear problem, C\^arstea, Feizmohammadi, Krupchyk, and Uhlmann show in a recent preprint~\cite{CaFeKrUh-arXiv26} that the Cauchy data on an arbitrary nonempty open part of the boundary determine the potential in dimension $n\ge 3$. Related arguments apply to Schr\"odinger-type operators on conformally transversally anisotropic manifolds~\cite{FeLiLi-APDE23}, to the nonlinear magnetic Schr\"odinger equation~\cite{KrUhYa-PAMS24,LaUhYa-arXiv24}, including partial data, and to a fractional model~\cite{LaZh-JDE23}. Local uniqueness near zero follows from the implicit function theorem. If $k$ is odd and $a>0$, the forward problem has a unique solution for all $g$ by monotonicity, and we use small data to obtain the expansion. For even $k$ or sign-changing $a$, however, the restriction to a local branch also avoids possible multiplicity. We refer to~\cite{DeMoSc-IP24} for a discussion of how weak nonlinearity can help inversion.

\begin{remark}\label{REM:Limitation Linearization}
Note that we use only one branch here, and much less is known for large data. For power-type nonlinearities, one could try to connect a large-data branch to the trivial branch by analytic continuation in a parameter and ask whether the identities extend along it. For first-order linearization in dimension two, we refer to~\cite{ImYa-JIIP13}, where the nonlinearity is determined on values attained along continuous paths of solutions starting at zero. We do not know of a corresponding result for the higher-order identities. We return to large data in [O1] of Section~\ref{SEC:Future}.
\end{remark}

\subsubsection{Moving away from small data}\label{SUBSEC:Large-Data}

\emph{Linearization without smallness.} In their earlier work, Isakov and collaborators used first-order linearization to determine a general reaction term~\cite{IsSy-CPAM94,IsNa-TAMS95}. Let us consider $-\Delta u+A(x,u)=0$ with $A(x,0)=0$ and $\partial_u A\ge0$, a sufficient monotonicity condition for uniqueness. If $u_g=u_A(g)$ is the solution for boundary value $g$, the Fr\'echet derivative of $\Lambda_A$ at $g$ is the DtN map of the linear equation
\[
  -\Delta v + q(x)\,v = 0 \text{ in } \Omega, \qquad q(x)=\partial_u A\big(x,u_g(x)\big).
\]
We are thus led to the inverse problem of recovering $q$ from this map. For an admissible path $g_t=tg$, $0\le t\le1$, we write $u_t=u_A(g_t)$ and recover $q_t=\partial_u A(x,u_t(x))$ for each $t$. We then solve the linearized Dirichlet problem with potential $q_t$ and boundary value $g$ to obtain $\dot u_t$, which gives us $u_t$ by integration since $u_0=u_A(0)=0$. Now $A(x,0)=0$ and $\frac{d}{dt}A(x,u_t(x))=q_t(x)\dot u_t(x)$, so a second integration determines $A(x,u)$ on the reachable set $\{(x,\tau):\tau=u(x)\text{ for some admissible solution }u\}$. Note that this set can be smaller than $\Omega\times\bbR$. In dimension $n\ge3$, Isakov and Sylvester~\cite{IsSy-CPAM94} use the complex geometrical optics solutions of Sylvester and Uhlmann for the linear step. In dimension two, Isakov and Nachman~\cite{IsNa-TAMS95} use Nachman's uniqueness theorem~\cite{Nachman-AM96}, which is proved by the $\bar\partial$ method. Their hypothesis is weaker than $\partial_uA\ge0$.

Here each boundary value determines a unique background solution, and the reaction term is recovered at the values taken by these solutions. For set-valued data, however, we may have several such solutions for the same boundary value.

For $-\nabla\cdot(\sigma(x,u)\nabla u)=0$, Sun~\cite{Sun-MZ96} shows that $g\mapsto\sigma(x,g)\partial_\nu u|_{\partial\Omega}$ determines $\sigma(x,u)$. If we take $g\equiv\tau$, we obtain a constant solution, and the linearization at this solution is the DtN map for the linear conductivity $\sigma(\cdot,\tau)$; see~\cite{SuUh-AJM97} for the anisotropic case. Note that for this equation the Dirichlet problem has a unique solution even for large boundary data.
 
\emph{Cauchy data sets.} Imanuvilov and Yamamoto~\cite{ImYa-JIIP13} consider $\Delta u+q(x)u-f(x,u)=0$ in a planar domain, where they use partial Cauchy pairs of solutions vanishing on the inaccessible boundary. For the simultaneous reconstruction, they assume $f(x,0)=\partial_u f(x,0)=0$, sufficient smoothness, and the coercivity and growth conditions in their corollary. If the partial Cauchy data sets are equal, the potentials $q$ are equal and the nonlinearities $f$ agree on values $(x,u(x))$ attained along continuous solution paths starting at zero for either equation. Johansson, Nurminen, and Salo~\cite{JoNuSa-TLMS26} consider $\Delta u+A(x,u)=0$ in dimension $n\ge2$. For a given solution $w$, they use the data
\[
  \cC^{w,\delta}(A):=\bigl\{(u|_{\partial\Omega},\partial_\nu u|_{\partial\Omega}):\ \Delta u+A(x,u)=0 \text{ in } \Omega,\ \ \|u-w\|_{C^{2,\alpha}(\overline\Omega)}\le\delta\bigr\}.
\]
In their comparison theorem, they assume that $A_j\in C^3(\bbR,C^{2,\alpha}(\overline\Omega))$ and that the local Cauchy data set for $A_1$ at $w$ is contained in the Cauchy data set of solutions for $A_2$ that are bounded in $C^{2,\alpha}(\overline\Omega)$. The data then determine $A(x,z)$ for $z$ near $w(x)$ up to the transformation $A(x,z)\mapsto\Delta\varphi(x)+A(x,z+\varphi(x))$, where $\varphi=\partial_\nu\varphi=0$ on $\partial\Omega$. They parametrize nearby solutions by solutions of the linearized problem, whose Dirichlet operator may have a kernel. Note that the reference solution can be large.

\emph{One unlabeled response per input.} Let us consider $-\Delta u+a(x)(u^3-u)=0$ with $a\in C^{2,\alpha}(\overline\Omega)$ and $n\ge2$. Suppose that for each admissible $a$ all solutions over a common nonempty open set $U\subset C^{2,\alpha}(\partial\Omega)$ form finitely many continuous branches $u_{a,p}:U\to C^{2,\alpha}(\overline\Omega)$ with invertible Dirichlet linearizations. We can then use one full Neumann trace for each $g\in U$ to determine $a$, even if we do not know the branch and the branch can change with $g$ (D3).

To see this, let $a_1$ and $a_2$ give the same data. The closed subsets of $U$ defined by $\partial_\nu u_{a_1,p}(g)=\partial_\nu u_{a_2,q}(g)$ cover $U$ as $(p,q)$ varies. Since the cover is finite, one of these sets contains a ball about some $g_0$. By the implicit function theorem, all solutions for $a_1$ near $w=u_{a_1,p}(g_0)$ lie on this branch. By continuity, the corresponding solutions $u_{a_2,q}(g)$ are locally bounded in $C^{2,\alpha}$. We thus have the inclusion required in~\cite[Theorem~1.3]{JoNuSa-TLMS26}. For $A_j(x,z)=-a_j(x)(z^3-z)$, the gauge transformation preserves the cubic coefficient $-a_j(x)$. Therefore $a_1=a_2$.

\subsubsection{A one-dimensional example: the full fiber versus the selected branch}
\label{SUBSEC:CI}

Let us now compare the three types of data for the one-dimensional Allen-Cahn, or Chafee-Infante, problem
\begin{equation}\label{EQ:CI}
  -u''+a\,(u^3-u)=0 \ \text{ in } (0,1),\qquad u'(0)=u'(1)=0,\qquad a>0.
\end{equation}
We obtain this problem from~\eqref{EQ:Nonlinear Elliptic} with $\sigma\equiv1$ and $f(u)=u^3-u$ by interchanging the roles of the two boundary traces. We prescribe the homogeneous Neumann pair $g=(0,0)$, abbreviated $g=0$, and measure the endpoint value $\cM u=u(0)$. We refer to~\cite{ChIn-AA74,Schaaf-Book90} for a description of the solutions and their branches. The constant solutions are $u\equiv0,\pm1$ for every $a$. The states $u\equiv\pm1$ minimize the energy and are dynamically stable for the parabolic flow, while the zero state is unstable. Nonconstant solutions bifurcate from zero at $a=(j\pi)^2$, $j=1,2,\dots$. For $(k\pi)^2<a\le((k+1)\pi)^2$ there are $2k$ such solutions, that is, a pair $\pm u_j$ for each $j\le k$, where $u_j$ is monotone on each of the $j$ subintervals of length $1/j$. We write $\alpha_j(a):=u_j(0)=\max u_j\in(0,1)$, so that $u_j(1)=(-1)^j\alpha_j(a)$. The fiber over $g=0$ is
\begin{equation}\label{EQ:CIfiber}
  \cC(a)\big|_{g=0}=\{0,\,\pm1\}\ \cup\ \bigl\{\pm\alpha_j(a):\ 1\le j<\sqrt a/\pi\bigr\}\subset\bbR .
\end{equation}
\begin{proposition}\label{PROP:CI}
(i) For $a\le\pi^2$, the fiber~\mbox{\eqref{EQ:CIfiber}} is $\{0,\pm1\}$. We thus cannot distinguish different values of $a$ in this range. (ii) For $a>\pi^2$, the fiber determines $a$. In other words, if $a_1,a_2>\pi^2$ and $\cC(a_1)|_{g=0}=\cC(a_2)|_{g=0}$, then $a_1=a_2$. More precisely, $a$ is a strictly increasing function of the largest element $\alpha_1(a)$ of the fiber in $(0,1)$. (iii) If we select the same stable constant state for every $a$, the (D2) measurement is constant. If we observe both stable constant states and no others in (D3), the visited support is always $\{-1,1\}$. In this case only the weights in the sampling law can give us additional information.
\end{proposition}
\begin{proof}
With the change of variable $y=\sqrt a\,x$, we rewrite~\mbox{\eqref{EQ:CI}} as $-u_{yy}+u^3-u=0$ on $(0,\sqrt a)$ with Neumann conditions at both ends. We are thus interested in the orbits of the planar system $u_y=p$, $p_y=u^3-u$ that start and end on the $u$-axis. For $0<\alpha<1$, the orbit through $(\alpha,0)$ is a closed curve around the origin inside the heteroclinic loop joining the saddles $(\pm1,0)$. It returns to the $u$-axis at $(-\alpha,0)$ after the half-period
\begin{equation}\label{EQ:Timemap}
  T(\alpha)=2\int_0^\alpha\frac{du}{\sqrt{2\,(F(\alpha)-F(u))}},\qquad F(u)=\frac{u^2}{2}-\frac{u^4}{4},
\end{equation}
which is the classical time map. Orbits through $(\alpha,0)$ with $|\alpha|>1$ are unbounded and never return. For the cubic nonlinearity $T$ is continuous and strictly increasing on $(0,1)$, with $T(0^+)=\pi$ and $T(\alpha)\to\infty$ as $\alpha\to1$~\mbox{\cite{ChIn-AA74,Schaaf-Book90}}. We can also verify these properties directly. With the change of variable $u=\alpha\sin\theta$, we obtain $T(\alpha)=2\int_0^{\pi/2}\bigl(1-\tfrac{\alpha^2}{2}(1+\sin^2\theta)\bigr)^{-1/2}d\theta$, whose integrand equals $1$ at $\alpha=0$, increases with $\alpha$, and for $\alpha=1$ equals $\sqrt2/\cos\theta$, which is not integrable at $\theta=\pi/2$. A nonconstant solution of~\mbox{\eqref{EQ:CI}} with $j$ monotone pieces exists if and only if $j\,T(\alpha)=\sqrt a$, that is, $\alpha=\alpha_j(a):=T^{-1}(\sqrt a/j)$, which requires $\sqrt a/j>\pi$. We have thus proved~\mbox{\eqref{EQ:CIfiber}} and (i). For (ii), $\alpha_1(a)=T^{-1}(\sqrt a)$ is strictly increasing in $a$, and $\alpha_1(a)>\alpha_j(a)$ for $j\ge2$ because $T^{-1}$ is increasing. Thus the largest element of the fiber in $(0,1)$ is $\alpha_1(a)$, and it determines $a=T(\alpha_1(a))^2$. To see (iii), we only need to observe that the stable constant states have the same traces for every $a$.
\end{proof}
 
Let us now derive a stability estimate that holds uniformly across the higher bifurcation points. We write $\Phi_a=\cC(a)|_{g=0}$ and fix $a_{\max}>\pi^2$. Let $r=T^{-1}(\sqrt{a_{\max}})$ and set $P(t)=T(t)^2$ on $[0,r]$, with $P(0)=\pi^2$. We then extend $P$ linearly from $(r,a_{\max})$ to $(1,\pi^2)$, and see from~\eqref{EQ:Timemap} that $P$ is Lipschitz. For $\pi^2\le a\le a_{\max}$, we have $\max_{h\in\Phi_a}P(|h|)=a$, since the constant states give $\pi^2$ and the nonconstant states give $a/j^2$. Comparing these maxima for two fibers, we obtain
\[
 |a-b|\le\operatorname{Lip}(P)\,\Haus(\Phi_a,\Phi_b),\qquad \pi^2\le a,b\le a_{\max}.
\]
 
For a nonconstant solution we have $0<|u(0)|<1$ and $a=j^2T(|u(0)|)^2$, where $j\ge1$ counts the monotone pieces. We can thus reconstruct $a$ when $j$ is known. Measuring $u(1)$ as well, however, determines only the parity of $j$ since $u(1)/u(0)=(-1)^j$.  

\emph{What can we learn from the folds?} Let us replace the Neumann condition in~\eqref{EQ:CI} by $u(0)=u(1)=g>0$. For $a\le\pi^2$, uniqueness follows by testing the difference equation against the difference of the solutions and using the Poincar\'e inequality. For $a>\pi^2$, the largest $g$ for which we have multiple solutions determines $a$.

By taking the absolute value of a minimizer of the energy functional, we obtain a nonnegative solution, which is strictly positive by the uniqueness of the solution to the initial value problem. Two positive solutions $u,v$ have to coincide. Indeed, at an interior maximum $r>1$ of $u/v$ we would have $(u-rv)''=ar(r^2-1)v^3>0$, a contradiction. Therefore any other solution has to change sign, and it follows from the equation and the first integral that its minimum $-\alpha$ satisfies $g\le\alpha<1$. In the variable $y=\sqrt a\,x$, the length of the orbit from $g$ to $-\alpha$ and back to $g$ is
\[
 L(\alpha,g)=T(\alpha)+2\int_0^g\frac{du}{\sqrt{2(F(\alpha)-F(u))}},\qquad
 m(g)=\min_{g<\alpha<1} L(\alpha,g).
\]
For $0<g<1$ we have $L_{\alpha\alpha}>0$. In fact, the same sine substitution as above yields $T''>0$, and the integrand is log-convex in $\alpha$ since $2(F(\alpha)-F(u))=(\alpha-u)(\alpha+u)(2-\alpha^2-u^2)/2$. By differentiation, $L_\alpha\to-\infty$ as $\alpha\downarrow g$, while $L\to\infty$ as $\alpha\uparrow1$. The unique minimum thus corresponds to a nondegenerate fold since $L_g>0$.

The length of any sign-changing solution is at least $m(g)$. Conversely, for any length in $[m(g),\infty)$ we have a solution with one interior minimum. We thus have multiple solutions if and only if $0<g<1$ and $\sqrt a\ge m(g)$. The minimum increases continuously from $\pi$ to infinity. To see this, we use $L_g>0$, take $\alpha=\sqrt g$ near zero and use the bound $m(g)\ge T(g)$ near one. We can therefore reconstruct the coefficient from the largest positive fold $g_*$ by $a=m(g_*)^2$. We return to the measurement of such folds in [O3] of Section~\ref{SEC:Future}.

\subsubsection{Parabolic analogue in reaction-diffusion}
\label{SUBSUBSEC:Reaction-Diffusion}

For reaction-diffusion equations we can measure the solution as a function of time or observe only the steady state it approaches.
 
Consider, for instance, the quasilinear parabolic equation $u_t-\nabla\cdot(\sigma(x,u)\nabla u)+a(x)f(u)=0$. We may be interested in reconstructing the reaction term $af(u)$, the coefficient $a$ for a prescribed nonlinearity $f(u)$, the nonlinear diffusion coefficient $\sigma(x,u)$, the initial condition, or a combination of these quantities~\cite{CaGhUh-SIAM23,ChRe-arXiv26,KaRu-IP19,KaRu-IPI20,KaRu-JMAA21}. As in the elliptic case, we can vary the Dirichlet data and measure the corresponding flux to obtain the parabolic DtN map on a time interval. The measurements can be made on the whole boundary~\cite{KiUh-ARMA23,KiLiLi-FMS24} or on part of it, as in the porous medium problem with known diffusion coefficient $\sigma\equiv1$ in the flux $\sigma\nabla u^m$~\cite{CaGhUh-SIAM23}. Similar inverse problems have been studied for nonlinear systems~\cite{DiLiLo-arXiv24,DiLiZh-JMB23,LiLiLiZh-IP22,LiLo-IP24}.
 
For bistable kinetics such as $f(u)=u^3-u$, different initial conditions may lead to different steady states under the same boundary forcing, even when each initial boundary value problem has a unique solution. Most results for time-dependent measurements use a single branch. One can, for instance, apply the small-data approach discussed above by perturbing a reference solution, which does not have to be zero~\cite{KiUh-ARMA23,KiLiLi-FMS24,LiLiLiZh-IP22,LiLo-IP24,DiLiZh-JMB23,DiLiLo-arXiv24}. Under suitable monotonicity or growth assumptions on $f(u)$~\cite{Isakov-ARMA93}, Carleman estimates and analysis of the parabolic DtN map lead to uniqueness and stability results~\cite{ChKi-JMPA18,MaVa-DCDSS21}. If we observe only the steady state, we may lose information on the coefficient. In Proposition~\ref{PROP:CI}, for instance, the two stable constant states are independent of the coefficient.

We have the same gauge ambiguity here as in the nonlinear elliptic problem. For the model $u_t-\Delta u+f(x,t,u)=0$, let $\varphi$ vanish at the initial time, and let both $\varphi$ and its normal derivative vanish on the lateral boundary. Then $u-\varphi$ solves the equation with $f(x,t,z)$ replaced by $(\partial_t-\Delta)\varphi+f(x,t,z+\varphi)$ and has the same lateral Cauchy data as $u$. This is the parabolic version of the gauge in~\cite{JoNuSa-TLMS26}. As in the elliptic case, the reachable set here also limits what we can reconstruct. This is because we probe $f$ only at values $(x,t,u(x,t))$ taken by solutions. Kian, Liimatainen, and Lin~\cite{KiLiLi-FMS24} recover a reaction term analytic in $u$ up to this gauge and show how nonlinear interactions remove the ambiguity in some cases.  

\emph{Reconstructions from snapshot or Turing pattern data.} In practice, we may only have measurements at one or two times. For the complex Ginzburg-Landau equation, Cheng and collaborators~\cite{ChLiZhZh-IP25} reconstruct the spatial profile of a source from local measurements at two different times, while Morales and Ram\'irez-Ganga~\cite{MoRa-arXiv25} use final-time data and Tikhonov regularization to estimate a source depending on both space and time. In some cases, we want to reconstruct reaction rates and diffusion coefficients from a stationary Turing pattern. Nonuniqueness can appear immediately. For instance, take the model $D\Delta U+R(U)=0$ with periodic or homogeneous no-flux conditions. If we replace $(D,R)$ by $(cD,cR)$ for any $c>0$, we do not change the stationary pattern. When this scaling is allowed, we thus have to fix a time scale even if we measure the entire pattern. Least squares and machine learning methods have been used for the reconstruction~\cite{ChWaSuWaJi-JMB24,MaEn-iScience24,ScSc-ML23}. Campillo-Funollet, Venkataraman, and Madzvamuse~\cite{CaVeMa-BMB19} use a Bayesian approach to estimate model parameters on a fixed domain and the growth law on an evolving domain.

\subsection{Inverse bifurcation problems}
\label{SUBSEC:Bifurcation}

In bifurcation theory one studies how solutions of a nonlinear equation change with a parameter. We review here some inverse problems in this setting, motivated, for instance, by applications in biological pattern formation and optics.

\subsubsection{An example in pattern formation}

Let us start with the Swift-Hohenberg model
\[
  u_t = \big(\lambda - (1 + \Delta)^2\big) u + a(x)\,u - u^3,
\]
on a periodic box $\Omega$ in $\bbR^2$. We vary $\lambda$ and seek to reconstruct a smooth real-valued periodic coefficient $a(x)$. Given a full steady state $u$ at a known $\lambda$, we have $a(x)=[(1+\Delta)^2u+u^3]/u-\lambda$ wherever $u(x)\ne0$. 
As we increase \(\lambda\), the zero solution loses its linear stability at a critical value \(\lambda_c(a)\). We are interested in the case where nonzero steady states bifurcate from zero at this value, which we call the onset of bifurcation.

Suppose that for each \(\lambda\) near onset we measure only the amplitude \(\alpha=\|u\|_{L^2(\Omega)}\) of each small nonzero steady state. The objective is then to reconstruct \(a(x)\) from the pairs \((\lambda,\alpha)\).

Let $L_a=(1+\Delta)^2-a(x)$. Linearizing the equation around $u=0$, we obtain $u_t=(\lambda-L_a)u$, from which we see that the threshold $\lambda_c(a)$ is the lowest eigenvalue of $L_a$. If $a$ is a constant, we have $L_a=L_0-aI$. In this case we can determine $a$ from the threshold alone since
\[
  a=\lambda_c(0)-\lambda_c(a),\qquad \lambda_c(0)=\min_{k\in\mathcal K}(1-|k|^2)^2,
\]
where $\mathcal K$ is the set of admissible Fourier wavevectors of the periodic box.

For a variable $a$, suppose that $\lambda_c(a)$ is simple and let $\phi$ be a real eigenfunction with $\|\phi\|_{L^2(\Omega)}=1$. Let $Q$ be the orthogonal projection in $L^2(\Omega)$ onto the span of $\phi$. To perform the Lyapunov-Schmidt reduction~\cite[Section~I.2]{Kielhofer-Book12}, we write $u=s\phi+\psi$ with $\psi\perp\phi$. Applying $I-Q$ and $Q$ to the steady state equation $L_a u+u^3=\lambda u$, we obtain
\[
  (L_a-\lambda)\psi=-(I-Q)(s\phi+\psi)^3,\qquad
  (\lambda-\lambda_c(a))s=\int_\Omega(s\phi+\psi)^3\phi\,dx.
\]
Since $L_a-\lambda$ is invertible on $\phi^\perp$ near onset, we deduce from the first equation that $\psi=O(s^3)$ in $H^4(\Omega)$. Dividing the second equation by $s\ne0$ and using $\alpha^2=s^2+\|\psi\|_{L^2(\Omega)}^2$, we obtain
\[
\lambda=\lambda_c(a)+\alpha^2\int_\Omega\phi^4\,dx+O(\alpha^4).
\]
We can thus determine $\lambda_c(a)$ and $\int_\Omega\phi^4\,dx$ from the measured curve. It is clear that translating $a$ and $u$ by the same amount leaves the curve unchanged. In fact, even two coefficients unrelated by an isometry can produce the same bifurcation curve near onset.

Let us give a simple example. We take $\Omega=(\bbR/\mathbb Z)^2$, where $\mathcal K=2\pi\mathbb Z^2$, and $a_\ell(x)=\eps\cos(2\pi\ell\cdot x)$ with $\ell=(5,0)$ or $(3,4)$ and $0<\eps\ll1$. The lowest eigenvalue, $1$ at $\eps=0$, remains simple. We claim that all small steady states near onset have the form $u(x)=U(\ell\cdot x)$ with $U$ of period one. To see this, we fix the mean of $u$ and project the equation onto the space of functions of mean zero. At $(\lambda,\eps,u)=(1,0,0)$ the linearization has eigenvalues $(1-4\pi^2|j|^2)^2-1>0$ for $j\in\mathbb Z^2\setminus\{0\}$, and is thus also invertible on the invariant subspace of modes in $\mathbb Z \ell \setminus\{0\}$. The claim then follows from uniqueness in the implicit function theorem.

In both cases $\Delta u=25U''(\ell\cdot x)$ and $\|u\|_{L^2(\Omega)}=\|U\|_{L^2(0,1)}$. We thus obtain the same equation for $U$ and hence the same amplitude curve. On the other hand, the maximum set of $a_{(5,0)}$ consists of five disjoint circles, while that of $a_{(3,4)}$ is connected since $3$ and $4$ are relatively prime. Thus no isometry relates the two coefficients.

We can use additional measurements to remove this ambiguity. For instance, assume that we also measure a weighted integral of $u^2$. When the lowest eigenvalue is simple, we obtain
\[
  \lim_{\alpha\to0}\frac{1}{\alpha^2}\int_\Omega b(x)u^2(x)\,dx
  =\int_\Omega b(x)\phi^2(x)\,dx,
\]
where $\phi$ is the corresponding normalized eigenfunction. In fact, one weight is sufficient to distinguish the two coefficients. Let $a_1\ne a_2$ be real trigonometric polynomials such that $L_{a_1}$ and $L_{a_2}$ have the same simple lowest eigenvalue $\lambda_c$ (with normalized eigenfunctions $\phi_1$ and $\phi_2$ respectively). Take $b=a_1-a_2$. Using $\phi_1$ as a trial function for $L_{a_2}$ and vice versa, we obtain
\[
   \int_\Omega b\phi_1^2\,dx\ge 0\ge\int_\Omega b\phi_2^2\,dx.
\]
Equality in the first inequality, for instance, implies that $\phi_1$ is also an eigenfunction of $L_{a_2}$ for $\lambda_c$. Therefore $b\phi_1=0$, which is impossible since the trigonometric polynomial $b$ would then vanish on an open set and thus everywhere. If $a$ is a linear combination of finitely many known real Fourier modes and $\lambda_c(a)$ is simple, we can thus determine $a$ by taking these modes as weights. We return to these measurements in [O7] of Section~\ref{SEC:Future}.

\subsubsection{Inverse bifurcation problem}

Let us now consider a general parameter-dependent equation
\begin{equation}\label{EQ:Bifurcation General}
  F(\lambda, u; a) = 0, \qquad F : \bbR \times X \times \cA \to Y,
\end{equation}
where $X$ and $Y$ are Banach spaces, $\lambda$ is the control parameter, and $a\in\cA$ is the unknown coefficient to be recovered. Let $(\lambda_0,u_0)$ lie on a known solution branch. If the kernel of $D_uF$ is nontrivial, this point is a candidate for bifurcation. After a change of variables, we may assume that the known branch is $u=u_0$, that is, $F(\lambda,u_0;a)=0$ for $\lambda$ near $\lambda_0$. Suppose that $F$ is $C^2$ in $(\lambda,u)$, the kernel of $D_uF(\lambda_0,u_0;a)$ is spanned by $\phi$, its range is closed of codimension one, and $D_\lambda D_uF(\lambda_0,u_0;a)\phi$ lies outside that range. It follows from the Crandall-Rabinowitz theorem that there is a unique local nontrivial branch through the point~\cite{CrRa-JFA71}. We refer interested readers to~\cite{Rabinowitz-JFA71} for a discussion of global continua of solutions and to~\cite{GoSc-Book85,Kielhofer-Book12} for the classification of bifurcations. 

Locally, we write $X=\ker D_uF\oplus X_1$ and $Y=\operatorname{ran}D_uF\oplus Y_1$, and let $Q:Y\to Y_1$ be the projection along $\operatorname{ran}D_uF$. We take both complements to be closed. We first solve the complementary equation $(I-Q)F(\lambda,u_0+s\phi+\psi;a)=0$ for $\psi=\psi(s,\lambda;a)$ in $X_1$. This is done by using the implicit function theorem, since at $(s,\lambda,\psi)=(0,\lambda_0,0)$ the derivative of the left-hand side with respect to $\psi$ is the restriction of $D_uF$ to $X_1$, which maps $X_1$ isomorphically onto $\operatorname{ran}D_uF$. Substituting this solution into the remaining equation, we obtain the finite-dimensional branching equation
\begin{equation}\label{EQ:Branching}
  \beta(s, \lambda; a) := Q\,F\big(\lambda, u_0 + s\phi + \psi(s,\lambda;a); a\big) = 0,
\end{equation}
whose zero set is locally homeomorphic to that of~\eqref{EQ:Bifurcation General}. This is precisely the Lyapunov-Schmidt reduction we used in the Swift-Hohenberg example. When the required derivatives exist, we can compute the leading Taylor coefficients of $\beta$ from the derivatives of $F$ and the complementary equation. Under appropriate nondegeneracy conditions, they give the bifurcation type, as well as the leading relation between amplitude and parameter.

 We can now formulate the inverse bifurcation problem as follows.
\begin{invproblem}\label{PROB:Inv-Bifur}
Recover $a$ in the model~\eqref{EQ:Bifurcation General} from the bifurcation diagram
\[
  \Sigma(a) := \{(\lambda, u) : F(\lambda, u; a) = 0\},
\]
either globally or in a neighborhood of $(\lambda_0, u_0)$. 
\end{invproblem}
In~\Cref{PROB:Inv-Bifur} the data consist of the solution diagram (D1). If we observe only $\cM u$, we have the pairs $(\lambda,\cM u)$ with $(\lambda,u)\in\Sigma(a)$. By~\eqref{EQ:Branching} the local solution diagram in reduced coordinates is the zero set of $\beta$. This set is preserved if we multiply $\beta$ by a smooth nowhere-zero factor. However, this multiplication can change the Taylor coefficients. We therefore need a normalization or additional structure to recover them~\cite{Healey-SIAM88,GoSc-Book85}. The bifurcation type and the amplitude-parameter relation constrain $a$. Folds and secondary bifurcations may provide additional information. A norm measurement, however, does not necessarily determine the sign of $s$.

\subsubsection{Progress in inverse bifurcation problems}

Let $\Omega\subset\bbR^n$ be a smooth bounded domain. We consider the nonlinear eigenvalue problem
\[
  -\Delta u+f(u)=\lambda\,u\,g(u) \quad\text{in }\Omega,\qquad
  u=0 \quad\text{on }\partial\Omega.
\]

\emph{Recovery from the midpoint value.} Let $\Omega=(0,1)$ and $f\equiv0$. We are interested in reconstructing $g>0$ from the pairs $(\lambda,h)$ on the first bifurcating branch, where $h=\cM u=u(1/2)$. The nontrivial solutions on this branch have no interior zeros and satisfy $u'(1/2)=0$ by symmetry. For either sign of $h\ne0$, $v=u/h$ increases from $0$ to $1$ on $(0,1/2)$. From the first integral, we obtain $(v')^2=2\lambda\int_v^1 s\,g(hs)\,ds$. Integrating $dx=dv/v'$ over this half-interval, we obtain the time map
\[
  \lambda(h)=2\left(\int_0^1\frac{dt}{\sqrt{\int_t^1 s\,g(hs)\,ds}}\right)^2,
\]
where $t=u(x)/h$. For $g\equiv g_0$ we obtain $\lambda=\pi^2/g_0$. Kamimura~\cite[Theorem~1.2]{Kamimura-ASNSP11} shows that $g\mapsto\lambda(\cdot)$ is a homeomorphism between suitable metric spaces. In other words, the curve determines $g$ on the interval of midpoint values, with continuous dependence in these metrics.

The same midpoint measurements are likely insufficient in a heterogeneous medium. Iwasaki and Kamimura~\cite{IwKa-JMB01} study a population model where the growth rate is given as a function of the population density at the midpoint. They show that, depending on the spatial heterogeneity, a finite-dimensional family of reaction laws can give exactly the same curve.

\emph{Recovery from an $L^q$-bifurcation curve.} Let us now take $g\equiv1$ and reconstruct $f$ from the pairs $(\lambda,\alpha)$, where $\alpha=\cM u=\|u\|_{L^q(\Omega)}$ and $u>0$ in $\Omega$. In one dimension, Shibata~\cite{Shibata-IP11} relates the behavior of this curve for large amplitudes to the growth of $f$. We refer to~\cite{Shibata-IJDE15,Shibata-TMNA17} for related results on cubic-like nonlinearities and oscillatory bifurcation curves.

For $q=2$ we measure the same quantity as in the Swift-Hohenberg example. The unknown here is a function of the solution, while in that example it is a function of the spatial variable. Under the assumptions below, for each $\alpha>0$ there is a unique positive solution pair $(\lambda(\alpha),u_\alpha)$ in any space dimension. Positivity thus selects one branch (D2).

\begin{theorem}[Informally adapted from~{\cite[Theorem~1.1]{Shibata-EJDE09}}]\label{THM:Shibata}
Suppose $g\equiv1$ and $f$ is real analytic on $[0,\infty)$ with $f(0)=f'(0)=0$. Assume that $f(s)/s$ is strictly increasing for $s>0$ and tends to infinity as $s\to\infty$. Let $G(s)=\int_0^s f(t)\,dt$ and assume that $G(2s)\le C G(s)$ for some $C>0$ and all $s\ge0$. Then the $L^2$-bifurcation curve $\lambda(\alpha)$ of positive solutions, $\alpha>0$, determines $f$ uniquely on $[0,\infty)$.
\end{theorem}

To see why the $L^2$ norm is useful, let
\[
  E(\alpha)=\min_{\substack{v\in H_0^1(\Omega),\ v\ge0\\
                            \|v\|_{L^2(\Omega)}=\alpha}}
  \int_\Omega\left(\frac12|\nabla v|^2+G(v)\right)dx.
\]
The minimizer is $u_\alpha$. Differentiating along the branch and using the equation for $u_\alpha$, we obtain
\[
  E'(\alpha)=\lambda(\alpha)\int_\Omega u_\alpha\,\partial_\alpha u_\alpha\,dx
  =\frac{\lambda(\alpha)}{2}\frac{d}{d\alpha}\|u_\alpha\|_{L^2(\Omega)}^2
  =\alpha\lambda(\alpha).
\]
Since $E(0)=0$, we can determine the minimum energy $E(\alpha)=\int_0^\alpha t\lambda(t)\,dt$ from the measured curve.

If $f_1$ and $f_2$ give the same curve, then $E_1=E_2$. Suppose $f_1\ne f_2$. By analyticity, $G_1-G_2$ has a fixed sign near zero. Interchanging indices if necessary, we may assume that $G_1(s)<G_2(s)$ for $0<s<\delta$. Since the positive branch bifurcates from zero, $\|u_{2,\alpha}\|_\infty<\delta$ for small $\alpha>0$. Taking $u_{2,\alpha}$ as a trial function for $E_1(\alpha)$, we obtain $E_1(\alpha)<E_2(\alpha)$, a contradiction. Note that for analytic $f$ we only use the curve for $0<\alpha<\alpha_0$ with arbitrary $\alpha_0>0$.

\emph{Reaction networks and systems biology.} In applications in biochemical networks, it is often the case that we can observe only part of the bifurcation diagram. For example, Otero-Muras, Yordanov, and Stelling~\cite{OtYoSt-BMCSB14} estimate kinetic parameters from dose-response curves of bistable biochemical switches. In designing a network, we prescribe features of the diagram and choose the parameters accordingly. Lu, Engl, and Schuster~\cite{LuEnSc-AMB06} use regularization to solve this problem for gene-regulatory networks.

\emph{Pattern-forming PDEs and data-driven reconstruction.} In the Swift-Hohenberg example we varied $\lambda$ and measured the amplitude of the steady states near onset. Suppose now that we have to reconstruct the bifurcation diagram itself from time-dependent measurements. Galaris and collaborators~\cite{GaFaGaKeSi-JSC22} first learn a coarse model from space-time data generated by lattice Boltzmann simulations and then compute its bifurcation diagram. In some cases, we can even compute branches of steady states that we have never observed. For instance, Nicolaou and collaborators~\cite{NiHuChBrKu-PRR23} identify a cubic-quintic Swift-Hohenberg equation from solutions that decay to zero and use numerical continuation to compute branches of localized steady states outside the observed parameter range.

Let us return to the Turing patterns in Section~\ref{SUBSUBSEC:Reaction-Diffusion}. Even when the initial value problem has a unique solution, different initial conditions can lead to different patterns for the same model parameters. If we observe only the final pattern on an unknown branch, we have (D3) data. Kazarnikov and collaborators~\cite{KaScHaMa-SIAM23} randomize the initial condition and use a correlation integral likelihood to estimate the parameters from a few patterns. In~\cite{KaScEpHaMa-JCP25} they use a single experimental image.

Suppose we repeat the noiseless experiment independently at a fixed $\lambda$. If there are finitely many possible patterns, it follows from Proposition~\ref{PROP:D3toD1} that, with probability one, we will eventually observe all those that occur with positive probability. Once the time scale is fixed, we can ask whether or not two sets of parameters can give the same set of patterns.

\subsection{Conservation laws and Hamilton-Jacobi equations}
\label{SUBSEC:Cons Law}

We now consider two inverse problems for evolution equations in which an admissibility condition selects a weak solution. In the first inverse problem, we know the equation. We seek all the initial data that lead to a prescribed final solution profile. In the second, the objective is to reconstruct the flux or the Hamiltonian from measurements of the selected solution.

\subsubsection{Forward non-uniqueness}

Scalar conservation laws
\begin{equation}\label{EQ:Cons Law}
  u_t + f(u)_x = 0, \qquad u(\cdot, 0) = u_0
\end{equation}
can admit infinitely many distributional weak solutions. For $f\in C^2(\bbR)$ and bounded initial data, the Kru\v{z}kov entropy condition selects the vanishing-viscosity solution~\cite{Kruzhkov-MU70}, and the resulting solution operator is an $L^1$-contraction semigroup for integrable differences~\cite{Dafermos-Book16,Bressan-Book00}. A similar situation occurs for the Hamilton-Jacobi equation
\begin{equation}\label{EQ:HJ}
  \varphi_t + H(\nabla \varphi) = 0, \qquad \varphi(\cdot, 0) = \varphi_0
\end{equation}
which can have many Lipschitz solutions satisfying the equation almost everywhere. In this case, the Crandall-Lions viscosity condition selects a unique solution~\cite{CrLi-TAMS83}. In one space dimension, let us take $u_0\in L^\infty(\bbR)$ and let $\varphi_0$ be a Lipschitz primitive of $u_0$. For $H=f$, the spatial derivative of the viscosity solution of~\eqref{EQ:HJ} is the entropy solution of~\eqref{EQ:Cons Law}. We thus have an example of (D2).

\subsubsection{Inverse design via backward viscosity solutions} 

We first assume that the Hamiltonian $H$ in~\eqref{EQ:HJ} is known, and thus so is the corresponding flux $f$ in~\eqref{EQ:Cons Law} in one space dimension. The objective is to reconstruct the initial state from the terminal profile.
\begin{invproblem}[Inverse Design]
Given the terminal profile $\varphi_T$ at time $T$, reconstruct the set of admissible initial data
\[
  \mathcal{I}(\varphi_T):=\bigl\{\,\varphi_0:\ \varphi(\cdot,T)=\varphi_T\,\bigr\},
\]
where $\varphi$ is the viscosity solution of~\eqref{EQ:HJ} with initial datum $\varphi_0$.
\end{invproblem} 
 
Let $S_T^+\varphi_0=\varphi(\cdot,T)$ be the time-$T$ map of the forward viscosity semigroup. Following Esteve and Zuazua~\cite{EsZu-SIAM20}, we first solve the equation backward from $\varphi_T$. We denote by $w$ the backward viscosity solution, that is, the limit of the solutions of $w_t+\eps\Delta w+H(\nabla w)=0$ with $w(\cdot,T)=\varphi_T$ as $\eps\downarrow0$. We set $S_T^-\varphi_T=w(\cdot,0)$ and introduce the set
\begin{equation}
  X_T(\varphi_T):=\bigl\{\,z-T\,\nabla H\bigl(\nabla\varphi_T(z)\bigr) : \varphi_T \text{ is differentiable at } z\,\bigr\}
\end{equation}
of points reached by the backward characteristics.

Recall that $\psi$ is semiconcave with constant $C$ if $\psi(x)-\tfrac C2|x|^2$ is concave.
\begin{theorem}[Informally adapted from~\cite{EsZu-SIAM20}]\label{THM:HJ-Design}
Let $T>0$, let $H\in C^2(\bbR^n)$ be superlinear with $D^2H(p)$ positive definite for every $p$, and take the initial and target data in $\operatorname{Lip}(\bbR^n)$. A target $\varphi_T$ is reachable if and only if $S_T^+S_T^-\varphi_T=\varphi_T$. For $H(p)=|p|^2/2$, this is equivalent to semiconcavity of $\varphi_T$ with constant $1/T$. If $\varphi_T$ is reachable, the set of all compatible initial data is
\begin{equation}\label{EQ:Preimage}
  {\mathcal{I}(\varphi_T)=\bigl\{\,\psi\in\operatorname{Lip}(\bbR^n):\ \psi\ge S_T^-\varphi_T \text{ on } \bbR^n,\ \
  \psi=S_T^-\varphi_T \text{ on } X_T(\varphi_T)\,\bigr\}.}
\end{equation}
\end{theorem}
Theorem~\ref{THM:HJ-Design} characterizes the reachable profiles and all the corresponding initial data, which are in general not unique. For an unreachable target, the pre-image is empty and $S_T^+S_T^-\varphi_T$ is the smallest reachable profile above the target. This profile is characterized by an obstacle problem in one dimension and for quadratic Hamiltonians in any dimension. In particular, for $H(p)=|p|^2/2$ it is the semiconcave envelope with constant $1/T$.
 
Note that~\eqref{EQ:Preimage} describes the pre-image under the single-valued viscosity flow (D2). For a reachable target, uniqueness follows by continuity if $X_T(\varphi_T)$ is dense. On the other hand, if the complement of $X_T(\varphi_T)$ contains a nonempty open set, we obtain an infinite-dimensional family of initial data by adding to $S_T^-\varphi_T$ any nonnegative Lipschitz function supported there.

The corresponding inverse problem for Burgers' equation
\begin{equation}\label{EQ:Burgers}
  u_t + (u^2/2)_x = 0
\end{equation}
is studied by Liard and Zuazua~\cite{LiZu-IEEE22}, who use generalized backward characteristics to characterize the initial data that lead to a prescribed terminal profile. The pre-image can be infinite-dimensional, but for the zero terminal profile it contains only the zero initial datum. In the case of one-dimensional scalar conservation laws, Colombo and Perrollaz~\cite{CoPe-JMPA20} characterize the attainable profiles. They also describe the geometry of the sets of initial data producing profiles. When the flux also depends on $x$, Colombo, Perrollaz, and Sylla~\cite{CoPeSy-CPDE24} give an example in which only one initial datum produces the prescribed terminal profile even though the profile contains a shock. We refer also to the work on attainable sets and controllability in~\cite{AnMa-SIAM98}.

\subsubsection{Recovering the flux}

We now turn to the reconstruction of the flux.
\begin{invproblem}[Flux Identification]
Recover the flux $f$ in~\eqref{EQ:Cons Law} on the range sampled by a family of initial data, up to an additive constant, from observables of the corresponding entropy solutions.
\end{invproblem} 
It is well known that, across a shock, the Rankine-Hugoniot condition
\[
  s = \frac{f(u_+) - f(u_-)}{u_+ - u_-}
\]
allows us to determine a secant slope of $f$ from measurements of the shock speed and the two one-sided states. If we have sufficiently rich measurements, we can determine the flux differences on the sampled interval. Note that, due to the fact that the equation and measurements are invariant under the map $f\mapsto f+C$, we need to fix one value of $f$ if we want to determine its absolute level. For a strictly convex flux, it was shown~\cite{KaTa-IP05} that the trajectory of the shock at large times determines the normalized flux on an interval, under a suitable choice of a single initial datum. Using the profiles of the entropy solutions at a fixed positive time for a family of Riemann initial data, Holden, Priuli, and Risebro~\cite{HoPaRi-IP14} gave a reconstruction and the corresponding error estimates. While the entropy condition ensures forward uniqueness, the flux is not necessarily uniquely determined outside the sampled interval.

\subsection{Mean field games}
\label{SUBSEC:MFG}

Mean field games (MFGs) describe Nash equilibria for a continuum of identical rational agents. Let $\Omega$ be the spatial domain and $[0,T]$ the time interval. We denote by $u$ and $m$ the value function and the population density, respectively. The model couples a backward Hamilton-Jacobi-Bellman equation for $u$ with a forward Fokker-Planck equation for $m$,
\begin{equation}\label{EQ:MFG}
\begin{cases}
 -\partial_t u - {\eta}\Delta u + H(x,\nabla u) = F(x,m) & \text{in } \Omega\times(0,T)\\
 \ \ \partial_t m - {\eta}\Delta m - \nabla\cdot\big(m\,\partial_p H(x,\nabla u)\big) = 0 & \text{in } \Omega\times(0,T)\\
 \ \ u(x,T) = G\big(x,m(\cdot,T)\big),\qquad m(x,0) = m_0(x), &\text{on } \Omega
\end{cases}
\end{equation}
where $H$ is the Hamiltonian, $\eta\ge0$ is the viscosity, and $F$ and $G$ are the running and terminal costs, respectively. The system is second order for $\eta>0$ and first order for $\eta=0$. In~\eqref{EQ:MFG} we assume that $H$ is differentiable in $p$ at the momenta considered. When the spatial domain has a boundary, we also prescribe lateral boundary conditions for $u$ and $m$. For $\Omega=\mathbb T^n$ we have periodic boundary conditions. The Hamilton-Jacobi-Bellman equation and the Fokker-Planck equation are coupled through the dependence of the costs on the density $m$. In general, the terminal cost may depend on the whole terminal density, although we use the local form $G(x,m(x,T))$ in Theorem~\ref{THM:MFG}.

\subsubsection{Forward non-uniqueness}

An equilibrium exists under quite general conditions. Under the standard hypotheses on the Hamiltonian, Lasry-Lions monotonicity of $F$ and $G$ is sufficient for uniqueness of the equilibrium~\cite{LaLi-CRM06I,LaLi-CRM06II}. In some cases one also has uniqueness for short horizons or small data~\cite{BaFi-COCV19}. When monotonicity fails, for instance with aggregating interactions, the system~\eqref{EQ:MFG} can have several equilibria. Bardi and Fischer give examples for every $T$ with a convex nonsmooth Hamiltonian and for large $T$ with a smooth Hamiltonian~\cite{BaFi-COCV19}. For a nonsmooth Hamiltonian, one has to specify how to select the drift where $\partial_p H$ is undefined. Cirant constructs infinitely many branches of oscillating solutions by local and global bifurcation~\cite{Cirant-JDE19}. In these examples, the forward solution operator is set-valued.

The data depend on the selection rule. For a linear-quadratic game, Delarue and Foguen Tchuendom compare the minimum-cost equilibrium, the limit of the $N$-player game, and the limit of vanishing common noise~\cite{DeFo-SPA20}. In their example, there are three equilibria, labeled by a parameter $A\in\{-1,0,1\}$, and the minimum-cost rule selects $A=0$. Under the assumptions of~\cite[Theorem~4]{DeFo-SPA20}, the two limits agree in law, each assigning probability $1/2$ to each of the equilibria $A=\pm1$. We thus have (D2) data for the minimum-cost rule and (D3) data for one unlabeled observation under randomized selection; see also [O3] in Section~\ref{SEC:Future}.

\subsubsection{Inverse problems for MFG models}

We can now formulate the inverse problem for the MFG system.
\begin{invproblem}
For the system~\eqref{EQ:MFG}, recover the running cost/coupling $F$, the terminal cost $G$, the Hamiltonian $H$, the viscosity $\eta$, or a combination of these quantities, from the (possibly set-valued) lateral boundary data
\[
  \bigl\{\,(u,m,\partial_\nu u,\partial_\nu m)\big|_{\partial\Omega\times(0,T)}\ :\ (u,m)\in\cS\,\bigr\},
\]
that is, the lateral Cauchy data of $(u,m)$ for the different equilibria $\cS$ of~\eqref{EQ:MFG} corresponding to each prescribed input. If we vary $m_0$, we record it together with the corresponding measurements. In the periodic setting we have no lateral boundary. One can then use as data the correspondence $m_0\mapsto u(\cdot,0)$ between the initial density and the value function at the initial time, as in Theorem~\ref{THM:MFG} below.
\end{invproblem} 
If both $H$ and $F$ are unknown, we need a normalization since adding the same function $c(x)$ to $H$ and $F$ leaves~\eqref{EQ:MFG} unchanged.
Let us mention two approaches.

\emph{Higher-order linearization.} Suppose we measure the value function at the initial time and vary the initial density near zero in the admissible class. The variation of $u$ does not enter the first linearized Fokker-Planck equation, but the two variables interact at higher orders.

\begin{theorem}[Informally adapted from~\cite{LiMoZh-IP23}]\label{THM:MFG}
Consider the time-dependent system on $\mathbb T^n$ with unit viscosity, $H(p)=|p|^2/2$, and a local terminal cost $G(x,m(x,T))$. Suppose $F(x,z)$ is time independent and $F,G$ vanish at $z=0$ and belong to the holomorphic class of~\cite{LiMoZh-IP23}. Then the initial value map $m_0\mapsto u(\cdot,0)$ on the locally unique small-solution branch, measured for all sufficiently small nonnegative $m_0\in C^{2,\alpha}(\mathbb T^n)$ of total mass at most one, determines $F$ and $G$ in that class.
\end{theorem}

In the stationary case, boundary measurements can be used. Under their admissibility assumptions, Ding, Liu, and Zheng recover the running cost and discount functions from full or partial DtN data~\cite{DiLiZh-SIAM25}. They also study the simultaneous reconstruction of the running cost and the internal geometry from partial boundary measurements~\cite{DiLiZh-arXiv24}. One can also linearize around stationary solutions which may themselves be unknown~\cite{LiLoZh-JLMS25,LiLo-Nonlinearity25}. We refer to~\cite{ReSoWa-JDE25} for the reconstruction of costs in multipopulation systems and to~\cite{LiLoZh-arXiv25} for a survey.

\emph{Carleman estimates.} To obtain stability and uniqueness results without the monotonicity assumption, one can apply Carleman estimates to the coupled forward-backward system. Klibanov and collaborators obtain H\"older and Lipschitz estimates for coefficient and retrospective problems~\cite{KlLiLi-SAM23,Klibanov-AMO23,KlAv-SIAM24}, while Imanuvilov, Liu, and Yamamoto establish unique continuation and Lipschitz stability for state determination and inverse source problems~\cite{ImLiYa-AML23,ImLiYa-IPI24}. When the agents share a Brownian motion in addition to their individual noises, we have a game with common noise, where the corresponding forward problem is a system of forward-backward stochastic PDEs. In this case, Liao and L\"u prove stability for state determination and uniqueness for an inverse source problem~\cite{LiLv-IP25}.

\emph{Reconstruction and numerics.} To reconstruct the interaction kernels and the ground metrics, Ding, Li, Osher, and Yin formulate the inverse problem as a PDE-constrained optimization problem~\cite{DiLiOsYi-JSC22}. A globally convergent convexification method is developed by Klibanov, Li, and Yang~\cite{KlLiYa-IPI25B}. We refer interested readers to~\cite{ReSoWaZh-IP24,ReSoTo-RMS26} for the reconstruction of a state-independent cost and for policy-iteration methods for inverse MFGs.

\subsection{Free boundary problems}
\label{SUBSEC:Freebdy}

In a free boundary problem, we determine both the solution $u$ of the PDE and the domain, or part of its boundary. Such problems arise, for instance, in fluid models in physics and biology. Let us consider two examples.

\subsubsection{Multiplicity in obstacle and Bernoulli problems}

The obstacle problem
\begin{equation}\label{EQ:Obstacle}
  \min(-\Delta u + f, \; u - \psi) = 0 \text{ in } \Omega, \qquad u = g \text{ on } \partial\Omega,
\end{equation}
has a unique solution for sufficiently regular data with $g\ge\psi$ on $\partial\Omega$, by strict convexity of the energy on the admissible set~\cite{Caffarelli-JFAA98}. Note that the interior free boundary $\Omega\cap\partial\{u>\psi\}$ depends nonlinearly and nonlocally on the data. For the Bernoulli problem
\begin{equation}\label{EQ:Bernoulli}
  \Delta u = 0 \text{ in } \Omega \setminus \overline K, \quad u = 0,\ |\nabla u| = Q \text{ on } \partial K, \quad u = g \text{ on } \partial\Omega,
\end{equation}
we take $Q>0$ constant. In this case we can have several solutions for the same control $(g,Q)$. Let us first consider the interior problem, where $\partial K$ is inside the fixed domain $\Omega$. In the settings of Flucher and Rumpf and of Henrot and Onodera, elliptic and hyperbolic solutions correspond to stable and unstable types for the linearized free boundary problem~\cite{FlRu-JRAM97,HeOn-ARMA21}. In the radial example below, these are the outer and inner circles, respectively. We refer to the results on existence, continuation, and convexity for other geometries and data in~\cite{FlRu-JRAM97,HeOn-ARMA21,HeSh-NA97}. In the exterior problem, where the free boundary surrounds a prescribed body, one has uniqueness in the classical convex setting.
 
Let $\Omega\subset\bbR^2$ be the unit disc and take $g\equiv1$. For $K=\overline{B_r}$ and $0<r<1$, the harmonic function with boundary values $0$ and $1$ in the annulus $r<|x|<1$ is given by $u(x)=\log(|x|/r)/\log(1/r)$. Substituting this function into the free boundary condition in~\eqref{EQ:Bernoulli}, we obtain
\begin{equation}\label{EQ:Bernoulli-disc}
  Q=\frac{1}{r\log(1/r)}\,.
\end{equation}
The function on the right is minimal at $r=1/e$, with value $Q^*=e$, and tends to infinity at both endpoints of $(0,1)$. We thus have no radial solution for $Q<e$ and two radial solutions for $Q>e$, with radii $r_-(Q)<1/e<r_+(Q)$. The elliptic radius $r_+(Q)$ tends to $1$ as $Q\to\infty$, while the hyperbolic radius $r_-(Q)$ tends to $0$. In the $(Q,r)$ plane, the two branches form a fold with turning point $(e,1/e)$.

\subsubsection{Inverse free boundary problems}

Our objective in the inverse Bernoulli problem is to reconstruct the free boundary $\partial K$ from measurements on the fixed boundary. As we have just seen, the same control $(g,Q)$ can give different free boundaries.
\begin{invproblem}
For the Bernoulli problem~\eqref{EQ:Bernoulli}, reconstruct the realized free boundary $\partial K$ from the prescribed control $(g,Q)$ and Neumann measurements on the fixed boundary, such as the full trace, its restriction to an open subset, or finitely many flux functionals. For the obstacle problem~\eqref{EQ:Obstacle}, reconstruct the coincidence set $\{u=\psi\}$ from the Cauchy data on $\partial\Omega$.
\end{invproblem}
To see why we need restrictions on the obstacles, take $f=0$ and $g\equiv1$. For any obstacle $\psi=1-\chi$ with $\chi\ge0$ smooth and positive near $\partial\Omega$, we have the same solution $u\equiv1$ and hence the same Cauchy data. The coincidence set $\{\chi=0\}$, however, can vary. Note that $g$ is fixed here, and we can do more by varying $g$. For $f=0$, C\^arstea and collaborators~\cite{CaLaLuOkZh-arXiv26} show that the full DtN map determines the obstacle $\psi$ itself if $\psi\in C^{2,1}(\overline\Omega)$, $\Delta\psi<0$ in $\Omega$, and $\psi|_{\partial\Omega}$ is known.

The problem of reconstructing an inclusion, a cavity, or a crack from boundary data is closely related to inverse free boundary problems; see, for instance,~\cite{FrVo-IUMJ89} for cracks and~\cite{Isakov-IP09} for a survey of obstacle determination.

Suppose we observe one Bernoulli solution without knowing how its branch was selected (D3). Under the assumptions of Theorem~\ref{THM:Bernoulli}, the Neumann trace on an open part of the fixed boundary determines the realized free boundary. In the disc example, this also identifies the branch. However, in general the shape may not tell us how the state was reached. With finitely many flux measurements, the answer depends on the measurements and the admissible shapes. The control $(g,Q)$ alone can give several free boundaries.

We have the following result for partial Neumann data.
\begin{theorem}\label{THM:Bernoulli}
Let $\Omega\subset\bbR^n$ ($n\ge2$) be a bounded domain with smooth connected boundary. Let $(K_j,u_j,Q_j)$, $j=1,2$, be classical solutions of~\eqref{EQ:Bernoulli} with the same datum $g\not\equiv0$. Assume that each $K_j\Subset\Omega$ is the closure of a nonempty bounded open set with $C^1$ boundary and $\Omega\setminus K_j$ is connected. We then have that $\partial_\nu u_1=\partial_\nu u_2$ on a nonempty open subset of $\partial\Omega$ implies that $K_1=K_2$, $u_1=u_2$, and $Q_1=Q_2$.
\end{theorem}
\begin{proof}
Let $\Gamma$ be the open subset of $\partial\Omega$ in the statement. Let $U$ be the connected component of $\Omega\setminus(K_1\cup K_2)$ that contains a neighborhood of $\partial\Omega$ in $\Omega$. Such a component exists since $\partial\Omega$ is connected and $K_1\cup K_2$ is a compact subset of $\Omega$. The harmonic functions $u_1$ and $u_2$ have the same Cauchy data on $\Gamma$. Therefore, by standard unique continuation, $u_1=u_2$ in $U$. Without loss of generality, assume that $K_2\not\subset K_1$. Since $K_2$ is the closure of its interior, the open set $D:=\Omega\setminus(\overline{U}\cup K_1)$ contains interior points of $K_2$ that do not belong to $K_1$. Therefore, $D$ is nonempty. The boundary of $D$ consists of points of both $\partial K_1$ (where $u_1=0$) and $\partial K_2\cap\partial U$ outside $K_1$ (where $u_1=u_2=0$ by continuity from $U$). It then follows from the maximum principle that $u_1=0$ in $D$. By analyticity, this equality holds in the connected set $\Omega\setminus K_1$. This contradicts the fact that $u_1=g\not\equiv0$ on $\partial\Omega$. We therefore conclude that $K_1=K_2$. It then follows that $U=\Omega\setminus K_1$, so that $u_1=u_2$, and $Q_1=|\nabla u_1|=|\nabla u_2|=Q_2$ on the common free boundary. The proof is complete.
\end{proof}
\begin{remark}
Note that the pair $(g,Q)$ does not uniquely determine the solution. In fact, in the unit disc with $g\equiv1$, the two discs $K=\overline{B_{r_\pm(Q)}}$ given by~\eqref{EQ:Bernoulli-disc} are solutions for the same $Q>e$. In the unit disc, if we can measure the total flux $\int_{\partial\Omega}\partial_\nu u\,ds=2\pi/\log(1/r)$, which is strictly increasing in $r$, we can distinguish the two solutions since we now have the additional information $\partial_\nu u=1/\log(1/r)$ on $|x|=1$.
\end{remark}
The proof of~\Cref{THM:Bernoulli} follows the standard argument for a Dirichlet obstacle observed from the exterior~\cite{Isakov-IP09}, and it applies to both branches. Note that we determine $K$ by unique continuation of harmonic functions from the Cauchy data, without using the free boundary condition. However, to get  a stability estimate for $K$, we will need a separate argument. There is a known result for the problem with zero Dirichlet data on the unknown boundary. The result is due to Alessandrini, Beretta, Rosset, and Vessella~\cite{AlBeRoVe-ASNSP00}. They prove a logarithmic stability estimate from one pair of Cauchy data under suitable assumptions on the geometry and on $g$. In the case of the unit disc with $g\equiv1$, the total flux $F>0$ distinguishes the two branches. Moreover, $r=\exp(-2\pi/F)$ is locally Lipschitz in $F$. In general, for $g\ge0$, the divergence theorem gives $\int_{\partial\Omega}\partial_\nu u\,ds=Q\,|\partial K|$, that is, the total flux is $Q$ times the surface measure of the free boundary. When $Q$ depends on $x$, the flux is $\int_{\partial K}Q(x)\,ds$, and the proof gives us only the values of $Q$ on $\partial K$. For general domains, it is interesting to know under what assumptions on the shape finitely many flux measurements determine $\partial K$ or identify the branch.

Let us now consider the reconstruction of a positive function $Q(x)$ together with the free boundary. In the unit disc, when $Q$ is radially symmetric, $g$ is a positive constant and $K=\overline{B_r(0)}$, the total flux $F$ determines both $r$ and $Q(r)$. We have
\[
  F=\frac{2\pi g}{\log(1/r)},\qquad r=\exp(-2\pi g/F),\qquad Q(r)=\frac{F}{2\pi r}.
\]
We can thus reconstruct $Q$ at all the radii that we reach by varying $g$. For a constant $Q$, for instance, the free boundary condition is $r\log(1/r)=g/Q$. When $g$ increases from $0$ to $Q/e$, the elliptic radius decreases from $1$ to $1/e$, while the hyperbolic radius increases from $0$ to $1/e$. In this example, the free boundaries of the stable solutions sweep out only the annulus $1/e<|x|<1$. To reach the remaining part of the disc, we need the unstable solutions. We will return to this problem in [O9] of Section~\ref{SEC:Future}.

Let us briefly mention a few other inverse problems involving free boundaries.

\emph{Inverse Stefan problems.} In a phase-change model, the moving interface is part of the solution, and the unknown can be a boundary flux, an initial condition, or a coefficient. Ghanmi, Mani-Aouadi, and Triki prove identifiability and stability for the boundary influx~\cite{GhMaTr-AA22} and the initial condition~\cite{GhMaTr-DCDSS22} in one-phase Stefan problems. Abdulla and collaborators use an optimal control formulation for parabolic inverse free boundary problems, for which they establish well-posedness and convergence of discretizations~\cite{Abdulla-IPI13}. They also apply the approach to coefficient identification in laser ablation~\cite{AbGoHa-JCAM20}.

\emph{Inverse obstacle and Signorini problems.} Here we are interested in determining the contact geometry or the constraint from exterior data. For isotropic elasticity with a Signorini condition, de Hoop, Lassas, Lu, Oksanen, and Zhao use one measurement of displacement and normal stress on an open part of the boundary to determine the obstacle up to a natural obstruction~\cite{DeLaLuOkZh-ARMA26}. Xu and Hu use one Cauchy pair for the Laplace equation to determine a polygonal Dirichlet obstacle together with a constant conductivity. Their uniqueness result assumes conditions on the input boundary value, and they also give a sampling reconstruction~\cite{XuHu-arXiv24B}. Both forward problems are uniquely solvable. In the second problem, the unknown is an inclusion, as in Theorem~\ref{THM:Bernoulli}. We refer to~\cite{SaSh-arXiv25} for a related use of free boundary techniques for non-scattering inclusions.

\emph{Geometric and financial free boundaries.} Phase-field regularization can be used to reconstruct cavities and inclusions in linear elasticity~\cite{AsBeCaRoVe-AMO22}. Quadrature domains provide another connection between domain determination and potential theory~\cite{Gustafsson-JAM90}. In the pricing of American options, the exercise boundary is part of the solution of the forward problem. Achdou~\cite{Achdou-SIAM05} studies the recovery of volatility from option prices.

\subsection{Nonlinear Schr\"odinger equation and bound states}
\label{SUBSEC:NLS}

We now consider the reconstruction of a potential in a nonlinear Schr\"odinger equation. For a range of energies we may have a ground state and several excited states, and these bound states form a bifurcation diagram with the energy as parameter. We discuss its relation to inverse bifurcation, inverse spectral theory and inverse scattering.

\subsubsection{Multiplicity of standing waves}

The stationary nonlinear Schr\"odinger equation
\begin{equation}\label{EQ:NLS Stationary}
  -\Delta u + V(x) u + |u|^{p-1} u = E u \text{ in } \Omega, \qquad u = 0 \text{ on } \partial\Omega,
\end{equation}
with $p>1$ can have several bound states $u_E^{(j)}$, $j=1,2,\ldots$, for a range of energies $E$. These solutions can be classified, for example, by their Morse index, symmetry, or nodal type~\cite{Rabinowitz-JFA71}. For $E$ above the first Dirichlet eigenvalue of $-\Delta+V$, one can minimize
\[
\int_\Omega\big[\tfrac12(|\nabla u|^2+(V-E)|u|^2)+\tfrac1{p+1}|u|^{p+1}\big]\,dx
\]
to obtain a ground state. If we fix the $L^2$ norm, $E$ is then a Lagrange multiplier. Excited states can be obtained by minimax methods. Since these states probe different parts of the potential well, it is natural to use measurements on $\{u_E^{(j)}\}_{j,E}$ to reconstruct $V$. Here we consider the case when $\Omega$ is bounded, $u\in H^1_0(\Omega)$ and $V$ is real and bounded. When $n\ge 3$, we also assume $p+1<2n/(n-2)$. If $\Omega=\bbR^n$, we need additional hypotheses on $V$ for the existence of localized states. Using scattering data is more natural in this case; see, for instance,~\cite{Cazenave-Book03}.

Let us denote by $\mu_1(V)<\mu_2(V)\le\cdots$ the Dirichlet eigenvalues of $-\Delta+V$ in a bounded $\Omega$. We multiply~\eqref{EQ:NLS Stationary} by the complex conjugate $\overline u$ and use integration by parts to obtain that $(\mu_1(V)-E)\int_\Omega|u|^2dx+\int_\Omega|u|^{p+1}dx\le0$. This shows that there is no nonzero bound state when $E\le\mu_1(V)$. Indeed, it has been shown that branches bifurcate from the zero solution at eigenvalues of odd multiplicity and locally extend toward larger energies~\cite{CrRa-JFA71,Rabinowitz-JFA71}. Near a simple eigenvalue $\mu_j(V)$ with $L^2$-normalized eigenfunction $\varphi_j$, we have $u\approx s\varphi_j$ and $E-\mu_j(V)\approx|s|^{p-1}\int_\Omega|\varphi_j|^{p+1}dx$. For real solutions in one space dimension, the $j$-th branch has $j-1$ interior zeros and extends over all $E>\mu_j(V)$~\cite{Rabinowitz-JFA71}. The full solution set at $E$ therefore includes the zero solution and the bound states on branches starting at lower energies. Therefore, we have more branches to consider as $E$ crosses successive eigenvalues.

\subsubsection{Inverse spectral and inverse scattering problems}

On a bounded domain, we consider the following inverse spectral problem.
\begin{invproblem}\label{PROB:NLS-Inverse}
Recover $V$ from the set $\bigl\{(E,\partial_\nu u|_{\partial\Omega}):\ u\not\equiv0 \text{ solves~\eqref{EQ:NLS Stationary}}\bigr\}$ of the energies and Neumann traces of all bound states, or from a part of this set, such as a single branch.
\end{invproblem}
For $-\Delta u+Vu=Eu$ these are classical inverse spectral problems. In one dimension, two spectra or the spectral measure determine the potential~\cite{Borg-AM46,GeLe-AMST51}, while in higher dimensions boundary spectral data determine $V$ by the Borg-Levinson theorem~\cite{NaSyUh-CMP88}. The boundary control method also applies to variable geometry~\cite{BeKu-CPDE92,KaKuLa-Book01}. For~\eqref{EQ:NLS Stationary} in one dimension, we show that the small-amplitude parts of the branches suffice, but we do not know of a corresponding result for nonlinear bound states in higher dimensions.
 
Let $\Omega=(0,1)$, $p>1$, and $V\in L^2(0,1)$ be real-valued. We denote the Dirichlet eigenvalues of $-d^2/dx^2+V$ by $\mu_1(V)<\mu_2(V)<\cdots$ and the corresponding eigenfunctions by $\varphi_n$. For each real bound state, we measure the energy and the derivatives at the two endpoints. We use $(u'(0),u'(1))$, for which the outward normal pair is $(-u'(0),u'(1))$. The data are
\begin{equation}
  \mathcal D(V):=\bigl\{(E,u'(0),u'(1)):\ 0\ne u\in H^1_0(0,1;\bbR),\ -u''+Vu+|u|^{p-1}u=Eu\bigr\},
\end{equation}
a subset of $\bbR^3$, which is the data set of Inverse Problem~\ref{PROB:NLS-Inverse} in one dimension.
\begin{proposition}\label{PROP:NLS}
(i) The closure of $\mathcal D(V)$ meets the axis $\{(E,0,0):E\in\bbR\}$ exactly in the points $(\mu_n(V),0,0)$, $n\ge1$, and $u'(1)/u'(0)\to\varphi_n'(1)/\varphi_n'(0)$ along every sequence in $\mathcal D(V)$ that converges to $(\mu_n(V),0,0)$. (ii) If $\mathcal D(V_1)$ and $\mathcal D(V_2)$ coincide in a neighborhood of the axis, then $V_1=V_2$. (iii) No finite collection of the pairs $\bigl(\mu_n(V),\varphi_n'(1)/\varphi_n'(0)\bigr)$ obtained in (i) uniquely determines $V$: for every $N$, there is $\widetilde V\neq V$ in $L^2(0,1)$ with the same Dirichlet spectrum as $V$ and the same ratios, for all $n\le N$.
\end{proposition}
\begin{proof}
Let $y(\cdot\,;E)$ solve $-y''+Vy=Ey$ with $y(0)=0$ and $y'(0)=1$. The zeros of $E\mapsto y(1;E)$ are precisely the eigenvalues $\mu_n=\mu_n(V)$. These zeros are simple since $\partial_Ey(1;\mu_n)\,y'(1;\mu_n)=\int_0^1y(x;\mu_n)^2dx>0$. We also have $y'(1;\mu_n)=\varphi_n'(1)/\varphi_n'(0)$. For a bound state $u$, we have $s:=u'(0)\neq0$ by uniqueness for the initial value problem. The function $w:=u/s$ then solves
\[
  -w''+Vw+|s|^{p-1}|w|^{p-1}w=Ew,\qquad w(0)=0,\quad w'(0)=1 .
\]
The linear solutions are uniformly bounded for $E$ in compact sets. By continuous dependence on parameters, $w$ exists on $[0,1]$ for all sufficiently small $|s|$. We also have $w\to y(\cdot\,;E)$ in $C^1([0,1])$ as $s\to0$, uniformly for $E$ in compact sets. Thus, if $(E_k,s_k,t_k)\in\mathcal D(V)$ with $E_k\to E_*$ and $s_k\to0$, we have $y(1;E_*)=0$. It follows that $E_*=\mu_n$ for some $n$ and $t_k/s_k\to y'(1;\mu_n)$. Conversely, $y(1;\cdot)$ changes sign at $\mu_n$. For any small $\delta>0$ and all sufficiently small $s\neq0$, we conclude from the intermediate value theorem that there exists an energy $E\in(\mu_n-\delta,\mu_n+\delta)$ such that $w(1)=0$. We thus have a bound state with $u'(0)=s$ and $u'(1)=s\,w'(1)$. This proves (i). It follows from (i) that the two sets in (ii) give the same $\mu_n$ and the same $\kappa_n:=\log|y'(1;\mu_n)|$ for all $n$. By the inverse Dirichlet spectral theory of P\"oschel and Trubowitz~\cite[Chapters~3 and~4]{PoTr-Book87}, these two sequences determine a potential in $L^2(0,1)$ uniquely. This proves (ii). To see (iii), recall that the $\kappa_n$ are free coordinates on the set of potentials with a given Dirichlet spectrum. We can thus change any one of them while keeping the spectrum and all the other $\kappa_m$ fixed.
\end{proof}
In Proposition~\ref{PROP:NLS}, by letting the amplitude go to zero on each branch, we obtain one eigenvalue and one endpoint derivative ratio. Unfortunately, finitely many such pairs do not uniquely determine the potential as indicated in (iii). This leaves open what we can reconstruct from one entire branch.  To see what else we can measure on such a branch, let $y_n=y(\cdot\,;\mu_n)$ and $s=u'(0)$. Multiplying the equation for $w=u/s$ by $y_n$, integrating by parts and using $w\to y_n$ along the branch, we obtain
\[
  \lim_{s\to0}\frac{E-\mu_n}{|s|^{p-1}}
   =\lim_{s\to0}\frac{\int_0^1 |w|^{p-1}w\,y_n\,dx}{\int_0^1 w\,y_n\,dx}
   =\frac{\int_0^1 |y_n|^{p+1}\,dx}{\int_0^1 y_n^2\,dx}.
\]
This shows that we can determine the ratio of the two integrals on the right from the rate at which the energy approaches the eigenvalue. It is not known whether the entire curve $(E,u'(0),u'(1))$ on one branch determines $V$. This is again an inverse bifurcation problem with a spatially varying unknown as in Section~\ref{SUBSEC:Bifurcation}.
 
Let us look at the linearization of this problem at $V=0$ for the positive solutions $u_E$, $E>\pi^2$, with $p=3$. For fixed $E$, the variation $w$ of $u_E$ in the direction $h\in L^2(0,1)$ satisfies
\[
  -w''+(3u_E^2-E)w=-h u_E,\qquad w(0)=w(1)=0.
\]
The linearized Dirichlet operator is invertible since $u_E>0$ is a first eigenfunction of $-d^2/dx^2+u_E^2-E$ with eigenvalue zero. If the linearized measurements vanish, we have $w'(0)=w'(1)=0$ as well. Multiplying the equation for $w$ by any solution $v$ of $-v''+(3u_E^2-E)v=0$ and integrating by parts, we obtain
\[
  \int_0^1 h(x)u_E(x)v(x)\,dx=0.
\]
We can take, for instance, $v=u_E'$. However, since $u_E$ is symmetric about $x=1/2$, this integral gives us information only on the odd part of $h$ about $1/2$. In fact, it shows that this odd part vanishes. To see this, we expand $u_E=\sum_{k\ge0}s^{2k+1}U_k$ near $E=\pi^2$ in powers of $s=u_E'(0)$, with $U_0=\sin(\pi x)/\pi$. Substituting the expansion into the equation, we find by induction that $U_k$ is a linear combination of $\sin((2j+1)\pi x)$, $0\le j\le k$, in which the coefficient of $\sin((2k+1)\pi x)$ is positive. The coefficient of $s^{2k+2}$ in $u_Eu_E'$ is therefore a linear combination of $\sin(2j\pi x)$, $1\le j\le k+1$, in which the coefficient of $\sin(2(k+1)\pi x)$ is positive as well. Since the integral above is analytic in $s$ and vanishes for all $E>\pi^2$, we conclude that $\int_0^1h(x)\sin(2j\pi x)\,dx=0$ for all $j\ge1$, that is, $h$ is even about $1/2$.

For the even part of $h$, we take the solution $v_E$ with $v_E(1/2)=1$ and $v_E'(1/2)=0$. To show injectivity of the linearized map, it remains to show that the products $u_Ev_E$, $E>\pi^2$, span a dense subspace of the functions in $L^2(0,1)$ that are even about $1/2$. We return to this question in [O10] of Section~\ref{SEC:Future}.

Meanwhile, if we know $V$ near one endpoint, small-amplitude measurements on a subset of the branches may be sufficient for uniqueness. Let $V_1,V_2\in L^\infty(0,1)$ and $\operatorname{supp}(V_1-V_2)\subset[0,1-\eps)$ for some $0<\eps<1$. By a result of Feizmohammadi and Kian~\cite[Theorem~1.1]{FeKi-AHP26}, $V_1=V_2$ if the eigenvalues and derivative ratios in Proposition~\ref{PROP:NLS}(i) agree for all $n$ in a set of upper density at least $1-\eps$. Let us mention that, with the normalization $\varphi_n'(0)=1$, the ratio in (i) is precisely the derivative $\varphi_n'(1)$ used in~\cite{FeKi-AHP26}.

To apply the same argument in higher dimensions, we have to recover the boundary spectral data from the small-amplitude limits. From a branch approaching zero at a simple Dirichlet eigenvalue, we can obtain the eigenvalue and the Neumann trace of the eigenfunction up to normalization. We also have to account for eigenvalues of even multiplicity. Note that the Borg-Levinson theorem uses traces of normalized eigenfunctions~\cite{NaSyUh-CMP88}. We do not know whether this normalization is necessary for the reconstruction of the potential and, if so, whether we can recover it by following the branches away from zero. 

Let us now vary the boundary value or the incoming state. In both cases below we use a branch on which the forward problem is uniquely solvable.

\emph{The small-data branch.} Let us fix $E$ and prescribe an inhomogeneous boundary value $g$ in~\eqref{EQ:NLS Stationary}, so that we have a semilinear elliptic equation as in Section~\ref{SUBSEC:Semilinear}. By the implicit function theorem, we have a local branch near $u=0$ when $E$ lies outside the Dirichlet spectrum of $-\Delta+V$. We obtain information on $V-E$ from the first linearization and, under suitable regularity and inverse uniqueness assumptions, on the nonlinear coefficients from higher-order linearizations. For the time-dependent nonlinear Schr\"odinger and Gross-Pitaevskii equations, Lassas, Oksanen, Sahoo, Salo, and Tetlow recover a time-dependent potential and a nonlinear coefficient from the small-data source-to-solution map~\cite{LaOkSaSaTe-SIAM25}.
 
For the real cubic equation in dimension $n\ge2$, suppose we know the local Cauchy data near a bound state under the regularity and comparison hypotheses of~\cite[Theorem~1.3]{JoNuSa-TLMS26}. In the notation of Section~\ref{SUBSEC:Semilinear}, $A_j(x,z)=(E-V_j(x))z-z^3$. The gauge transformation produces a quadratic coefficient $-3\varphi(x)$. Since the two polynomials agree on an interval of $z$, their coefficients agree. Comparing the quadratic coefficients, we obtain $\varphi=0$. Comparing the linear coefficients then gives $V_1=V_2$. Note that here we vary the boundary value. Inverse Problem~\ref{PROB:NLS-Inverse} uses only bound states with $g=0$ as $E$ varies.

\emph{Determining the nonlinearity from the scattering map.} Suppose that a solution of a dispersive equation behaves asymptotically like a free solution as $t\to-\infty$ and as $t\to+\infty$. The scattering map takes the incoming free state to the outgoing free state, and is well defined for the small data considered here. The objective is to recover the nonlinearity from this map.
\begin{theorem}[Informally adapted from~\cite{KiMuVi-PAMS23}]\label{THM:NLS}
Consider $i\partial_tu=-\Delta u+N(u)$ on $\bbR\times\bbR^2$. Let $N(u)=h(|u|^2)u$, where $h$ is continuous on $[0,\infty)$, differentiable on $(0,\infty)$, $h(0)=0$, and $|h'(s)|\le C(1+s^{r/2-1})$ for some $r\ge2$ and $s>0$, as in the admissible class of~\cite{KiMuVi-PAMS23}. For a given exponent $r$, the incoming states belong to $H^1(\bbR^2)$ and are sufficiently small in $H^{1-2/r}(\bbR^2)$. If the scattering maps for two admissible nonlinearities agree on the intersection of their small-data domains, the nonlinearities agree.
\end{theorem}
We can use the scattering map to reconstruct more general nonlinearities~\cite{KiMuVi-Nonlinearity25}. For instance, Hogan, Murphy, and Grow~\cite{HoMuGr-JMAA23} recover a cubic nonlinearity, while Murphy~\cite{Murphy-CPDE23} recovers a spatially dependent coefficient. We refer to~\cite{Weder-M2AS01,Watanabe-TJM01,Sasaki-CPDE08} for earlier reconstruction results. Of particular interest to us here is the one-dimensional problem studied by Weder~\cite{Weder-M2AS01}, where both the potential and the nonlinear coefficients are recovered from the small-amplitude limit of the scattering operator. Here we use the nonlinear interaction of small time-dependent solutions on a single branch (D2) as in Section~\ref{SEC:Framework}.

We can also use the scattering map near a nonzero incoming state. For $i\partial_t u+\Delta u=a(x)|u|^2u$ in three space dimensions, Sun~\cite[Theorem~4.1]{Sun-arXiv26NLS} shows that knowledge of the map in a neighborhood of such a state in $H^1(\bbR^3)$ determines $a$, assuming that $a\ge0$, $a$ and $\nabla a$ are bounded, and $x\cdot\nabla a\le0$.

\subsection{Nonlinear wave equations}
\label{SUBSEC:NL Wave}
 
We review two inverse problems for nonlinear waves. The first uses interactions of singularities for semilinear or quasilinear equations on a Lorentzian manifold. In the second, we are interested in reconstructing the coefficient of acoustic nonlinearity in high-intensity focused ultrasound. Higher-order linearization, developed for the first problem, also applies to the second.

The results below concern a branch on which we have forward uniqueness. For large amplitudes, however, wave steepening can lead to shocks and the loss of classical solutions, in which case we may have several weak solutions and need an admissibility condition to select one, as in Section~\ref{SUBSEC:Cons Law}. In nonlinearity-parameter tomography, we may need amplitudes beyond the range of these results; see [O6] in Section~\ref{SEC:Future}.

\subsubsection{Higher-order linearization for nonlinear waves}

We formulate the first inverse problem as follows. 
\begin{invproblem}
For the semilinear (or quasilinear) wave equation 
\begin{equation}\label{EQ:NLWave}
    {\Box_{\mathsf g}u+a(x)\,u^{m}+\cdots=\mathsf f}
\end{equation}
on a Lorentzian manifold, determine the metric $\mathsf g$ up to the applicable gauge from the source-to-solution map, or recover coefficients of the nonlinearity when the metric is known. The corresponding boundary problem uses a DtN map.
\end{invproblem}
For an analytic nonlinearity, the dots in~\eqref{EQ:NLWave} can represent higher powers such as $\sum_{j>m}a_j(x)u^j$. In the quasilinear case, they can also include terms involving derivatives, for instance, quadratic forms in $\nabla u$ or principal coefficients depending on $(u,\nabla u)$. Interactions of distorted plane waves can generate new singularities whose amplitudes depend on the unknown coefficients. Gaussian beams, on the other hand, are smooth waves concentrated along rays. Measurements of nonlinear interactions through a source-to-solution or DtN map can determine the conformal class of the metric~\cite{KuLaUh-IM18,LaUhWa-CMP18} or coefficients of the nonlinearity on a given space-time~\cite{LaUhWa-CMP18,HiUhZh-IMRN22}.
\begin{theorem}[Informally adapted from~\cite{KuLaUh-IM18}]\label{THM:NLWave}
\tolerance=3000 \emergencystretch=3em 
Let $(M,\mathsf g)$ be a smooth globally hyperbolic Lorentzian manifold of dimension $3+1$. On a fixed time slab, consider $\Box_{\mathsf g}u+a(x)u^2=\mathsf f$ with smooth nowhere-vanishing $a$ and zero past, so $u=0$ outside the causal future of $\operatorname{supp}\mathsf f$. Let $\mathcal O$ be an observation neighborhood of a timelike path with two marked points $p_-$ and $p_+$ in chronological order. We take the slab to contain $\mathcal O$ and the causal diamond between the two points. The map $\mathsf f\mapsto u|_{\mathcal O}$ for sufficiently small sources in $C^6_0(\mathcal O)$ determines the topological and differentiable structure and the conformal class on $I^+(p_-)\cap I^-(p_+)$, up to diffeomorphism.
\end{theorem}

We refer to~\cite{KuLaUh-IM18,LaUhWa-CMP18,WaZh-CPDE19,FeLaOk-FMP21,HiUhZh-IMRN22,UhZh-DCDS21} for related results on nonlinear wave equations. For a known space-time, Lassas, Uhlmann, and Wang~\cite{LaUhWa-CMP18} recover the Taylor coefficients of order four and higher of the nonlinearity from suitable wave interaction measurements. S\'a Barreto and Stefanov use high-frequency waves to recover nonlinearities odd in $u$ and the coefficient of a prescribed even power~\cite{SaSt-AA24}. For nonlinearities quadratic in $\nabla u$, Uhlmann and Zhang determine the conformal class~\cite{UhZh-JDE22}. For systems of equations, Chen, Lassas, Oksanen, and Paternain recover Hermitian connections from a cubic wave equation~\cite{ChLaOkPa-JEMS22} and solve the inverse problem for Yang-Mills equations~\cite{ChLaOkPa-CMP21}. We refer to~\cite{DeUhWa-MA19,DeUhWa-AIHP19} for elastodynamics and interactions at interfaces, and to~\cite{LaLiPoTy-APDE25} for H\"older stability estimates for semilinear wave equations on Lorentzian manifolds.

As in Section~\ref{SUBSEC:NLS}, one can also use scattering data. For a class of defocusing energy-critical wave equations in three space dimensions, S\'a Barreto, Uhlmann, and Wang~\cite{SaBaUhWa-PAA22} determine the nonlinearity from the scattering operator by linearizing about nonzero solutions and studying the interactions of the resulting waves.

\subsubsection{Nonlinear ultrasound models}

Let us now consider the quasilinear wave equations of nonlinear acoustics. In the Westervelt model, the acoustic pressure $u$ satisfies
\begin{equation}\label{EQ:Westervelt}
  \partial_t^2 u - c(x)^2\Delta u - b\,\Delta\partial_t u
   = \kappa(x)\,\partial_t^2\!\big(u^2\big),
\end{equation}
where $\kappa=(1+B/(2A))/(\rho_0 c^2)$ in this pressure normalization, $B/A$ is the acoustic nonlinearity parameter, and $\rho_0$ is the equilibrium density. Here $c(x)$ is the sound speed and $b$ represents diffusion due to attenuation. Fractional models are also used to describe attenuation. The Kuznetsov and Jordan-Moore-Gibson-Thompson (JMGT) models include effects such as gradient nonlinearities and relaxation, where the relaxation addresses the infinite signal speed in diffusive models.

In nonlinearity-parameter tomography, we are interested in reconstructing $\kappa(x)$, sometimes together with $c(x)$ and the damping, from boundary or interior pressure measurements. Kaltenbacher and Rundell study identifiability of $\kappa$ from boundary observations~\cite{KaRu-IPI21}, recovery of a general nonlinear term~\cite{KaRu-M2AS22}, simultaneous recovery of $\kappa$ and sound speed~\cite{KaRu-IP23}, and fractional attenuation~\cite{KaRu-MC22}. We refer to~\cite{Kaltenbacher-IP25} for a frequency-domain JMGT formulation and~\cite{Kaltenbacher-ECM26} for a survey.

For $b=0$ and known $c(x)$ in~\eqref{EQ:Westervelt}, Acosta, Uhlmann, and Zhai~\cite{AcUhZh-SIAM22} use the second-order linearization of the DtN map and Gaussian beams to obtain a weighted geodesic ray transform of $\kappa$. Under suitable assumptions on the geometry and the observation time, they prove uniqueness and give a numerical reconstruction. Uhlmann and Zhang show that the DtN map determines the nonlinearity in a Westervelt-type model~\cite{UhZh-SIAM23}. We refer to~\cite{Zhang-arXiv23,LiZh-JDE24} for a damped extension and a strongly damped, time-dependent extension, and to~\cite{FuYaYu-IP24} for the reconstruction of a time-dependent nonlinearity in a third-order JMGT model. Eptaminitakis and Stefanov recover $\kappa(x)$ by relating the phase shifts of transmitted high-frequency wave packets to an X-ray transform~\cite{EpSt-SIAM24}. Using complex time-periodic excitations of sufficiently high frequency, Acosta and Palacios determine the sound speed, diffusivity, and nonlinearity simultaneously from first- and second-harmonic Cauchy data on the boundary~\cite{AcPa-SIAM26}. In all these results, we have a unique smooth solution on the branch under consideration. It is, however, less clear how to use measurements when shocks form and we need an entropy-type condition to select a weak solution.
 
\subsection{Classification of methodology}

Let us summarize the methods according to the types of data introduced in Section~\ref{SEC:Framework}.

\begin{enumerate}[label=(M\arabic*),leftmargin=*]

  \item \textbf{Set-valued data: Cauchy data sets and bifurcation diagrams.} For data of type (D1), we can study a local Cauchy data set~\cite{ImYa-JIIP13,JoNuSa-TLMS26} or relate amplitudes and turning points to the coefficient through time maps or the branching equation~\eqref{EQ:Branching}~\cite{Shibata-IP11,Kamimura-ASNSP11,CrRa-JFA71,GoSc-Book85}.

  \item \textbf{Linearization around a unique branch.}  By differentiating along a prescribed branch (D2), we obtain identities such as~\eqref{EQ:kth-ID}. Under the hypotheses in Section~\ref{SUBSEC:Large-Data}, equality of the unlabeled data (D3) implies equality of two local DtN maps on an open set.
  
  \item \textbf{Selection by a physical principle.} The entropy and viscosity conditions in Section~\ref{SUBSEC:Cons Law} and the positivity condition in Theorem~\ref{THM:Shibata} select the solutions we observe, so that we have (D2) data in each case.
  
  \item \textbf{Carleman estimates and unique continuation.}  Carleman estimates can be used to obtain conditional stability for coefficients or states. In Theorem~\ref{THM:Bernoulli}, we use unique continuation to identify the free boundary from one unlabeled observation (D3).

  \item \textbf{Microlocal and scattering methods.} On a branch where the forward problem is uniquely solvable (D2), we can obtain information on the geometry or the coefficients from new singularities~\cite{KuLaUh-IM18}, phase shifts~\cite{EpSt-SIAM24}, or the scattering map~\cite{KiMuVi-PAMS23}.
\end{enumerate}
  
\section{Open problems and future directions}
\label{SEC:Future}

While we have surveyed a large body of results in this interesting area of inverse problems for nonlinear PDEs, it is clear that many interesting problems are yet to be investigated. Two obvious examples of great practical importance are as follows. First, in deriving~\eqref{EQ:Bilinear ID}, we assumed that we could prescribe arbitrarily small boundary values and measure the corresponding Neumann data on the branch through zero. In practice, we often have to use a large input to observe the nonlinear effect. Second, in many applications, we have several solutions for the same input, but we do not know which one we measured. We discuss below some possible directions for future investigations centered around, but not exclusively limited to, these two situations.

\subsection{Large data and unknown branches}

\paragraph{[O1] Inverse problems on large-data branches.} Let us take, for instance, $f(u)=u^3-u$ in~\eqref{EQ:Conductivity Nonl} with $a>0$ and $n\ge3$. Let $u_0$ be a large solution with invertible Dirichlet linearization. On this branch we reconstruct $q=a(3u_0^2-1)$ from the first derivative of the DtN map~\cite{SyUh-AM87} and then $r=6au_0$ from the second as in~\eqref{EQ:Bilinear ID}. We thus have the reconstruction $a=(\sqrt{q^2+r^2/3}-q)/2$. In terms of partial data, by~\cite[Theorem~1.5 and Corollary~1.6]{CaFeKrUh-arXiv26}, we can use an open subset $\Gamma$ of $\partial\Omega$ for both the perturbations and the measurements. How universal is such a linearization technique with respect to the form of nonlinearity in the model? For instance, for a prescribed $\sigma(x,u)$ in~\eqref{EQ:Nonlinear Elliptic}, under what conditions on $\sigma$ and $f$ can we reconstruct $a$ from the first two derivatives of the DtN map at a large boundary datum? Moreover, how does the stability of the reconstruction by the method depend on the background solution \(u_0\), especially when the linearized Dirichlet problem is close to being singular?
 
\paragraph{[O2] Hidden-branch (D3) inverse problems.} In some experiments~\cite{BaKaElGi-PRA04}, we can vary the intensity of the incident beam while keeping its spatial profile fixed. In other words, for the equation in [O1], we can probe with a parameterized family of input data $g=\tau g_0$ with $\tau$ in a bounded open interval $I$. For each $\tau$ value, we measure one Neumann trace without knowing the branch. Can we find a profile $g_0$ for which these data determine any positive $a\in C^{2,\alpha}(\overline\Omega)$? Kian et al.~\cite{KiLiWaZh-arXiv24} use such inputs to reconstruct a nonlinearity $F(u)$ when the solution is unique. We are not aware of any result in the general case of multiple branches. In the case of finitely many regular branches (as in Section~\ref{SUBSEC:Large-Data}), equal data give us two branches with identical Neumann traces on a subinterval of $I$. Let $u_\tau$ be the solution on one such branch. Linearizing with respect to $a$ in the direction $h$, we obtain the integrals of $h$ against $(u_\tau^3-u_\tau)v$, where $v$ solves the linearized equation $-\Delta v+a(3u_\tau^2-1)v=0$. Are these products complete in $L^2(\Omega)$ as we vary $\tau$ and the boundary value of $v$? How much can we gain by adding a second or even a third profile?

\paragraph{[O3] Coefficient-dependent selection and hysteresis data.} In [O2] we do not know how the solution is selected. In some experiments, however, the selection depends on the coefficient and can itself be used as data. Consider, for instance, the problem of imaging nucleation centers in ferroelectric materials by measuring switching voltages~\cite{JeRoChEtAl-NM08}. In Section~\ref{SUBSEC:CI} we reconstructed a constant $a$ from one fold in one space dimension. Let us now consider an $a(x)$ that varies in space. We take $f(u)=u^3-u$ in~\eqref{EQ:Conductivity Nonl} with $a>0$ and $n\ge2$, and $g=\tau G_{y,z}$ with $G_{y,z}=g_0(\cdot;y)+g_0(\cdot;z)$, where $g_0(\cdot;y)$ is supported near $y\in\partial\Omega$. We would like to reconstruct $a$ from the location $\tau_*(y,z)$ of a simple fold, as in Figure~\ref{FIG:Data}, when we move the probes. Note that if $a$ is radial in the unit disc and we use only one probe, rotating it gives us only one number.

Let $\phi$ span the Dirichlet kernel of $-\Delta+af'(u_*)$ at the fold solution $u_*$. Differentiating with respect to $a$ and integrating by parts, we obtain
\[
D_a \tau_*(y,z)[h]=-\frac{\int_\Omega h f(u_*)\phi\,dx}{\int_{\partial\Omega}G_{y,z}\,\partial_\nu\phi\,ds}.
\]
The denominator is nonzero by transversality. Therefore, to show the uniqueness in the linearized problem, we need to know the completeness of the products $f(u_*)\phi$ in $L^2(\Omega)$ as we vary $y$ and $z$. Does this completeness result hold? 
 
For the corresponding parabolic equation $\partial_t u-\Delta u+a(x)(u^3-u)=0$ with fixed $g$ and a known distribution of initial states, we are also interested in what the probabilities of reaching different steady states~\cite{MeHeMaKu-NP13} tell us about $a$. In Proposition~\ref{PROP:CI}(iii), for instance, only these probabilities can give us information on $a$.

\subsection{Stability and numerical reconstruction}

\paragraph{[O4] Stability estimates for set-valued data.} Let $a$ in [O1] belong to a compact set of positive functions in the space spanned by the first $N$ Neumann eigenfunctions of $-\Delta$. For inputs in a $C^{2,\alpha}$ ball of radius $\delta$ about $g_0$, we seek an estimate of the form
\[
\|a_1-a_2\|_{L^\infty(\Omega)}
\le C_{N,\delta}\sup_{p\in\cC_J(a_1)}\inf_{q\in\cC(a_2)}\rho(p,q),
\]
where $\rho$ is given by the $C^{2,\alpha}\times C^{1,\alpha}$ norm. Even for the full graph, uniqueness and compactness alone do not give us Lipschitz stability; see~\cite{AlSa-ARMA22}. Near a simple fold, a perturbation of $a$ that moves the fold can produce a large change in the Neumann trace at fixed input, while the Cauchy graph itself changes very little.

As in [O1], the first derivative of the DtN map on a branch is the DtN map for the potential $q=a(3u_0^2-1)$. For piecewise constant potentials on $N$ subdomains, Beretta, de Hoop, and Qiu~\cite{BedeQi-SIAM13} give an example where the Lipschitz constant grows at least as fast as $\exp(cN^{1/(2n-1)})$. Can we observe more branches to slow down the growth in $N$? If so, which branches do we have to observe? Note that, for $g_0=1$, $u=1$ is a solution for all $a$. If we use only this branch, we thus have $C_{N,\delta}\ge c/\delta$.

\paragraph{[O5] Numerical methods.} For the inputs $\tau g_0$ in [O2], we can use more values of $\tau$ or repeat some measurements at the same $\tau$ to observe other branches. For a given sampling law, we would like to know how to distribute $M$ measurements among the inputs to minimize the expected reconstruction error.

Given the pairs $(g_k,h_k)$, $1\le k\le M$, we can compute the branches by numerical continuation~\cite{AlGe-Book03} and minimize
\[
J(a)=\sum_{k=1}^M\operatorname{dist}_{\rho}^2\big((g_k,h_k),\cC(a)\big).
\]
If the noiseless pairs cover the visited graph to within $\eta$ and the noise is bounded by $\sigma$, the estimate in [O4], when available for these inputs, bounds the error by $C_{N,\delta}(\eta+\sigma+\sqrt{J(a)})$. Finite samples cannot give arbitrarily small $\eta$ on the whole input ball in [O4].

As in finite mixture problems~\cite{Teicher-AMS63,AlMaRh-AS09,AnGeHsKaTe-JMLR14}, we can alternate between assigning measurements to branches and updating $a$. A difficulty in applying Newton methods~\cite{EnHaNe-Book96,KaNeSc-Book08} is that $J$ may lose differentiability when two branches are equally close~\cite{DoRo-Book14,RoWe-Book98,ClKhSaTa-Opt19}. With the solutions as additional unknowns~\cite{Kaltenbacher-SIAM16}, it is of great interest to determine which ones we have to initialize on the correct branches for convergence.

\subsection{Problems for specific models}

\paragraph{[O6] Nonlinear acoustics after shock formation.} For known $c(x)$ in~\eqref{EQ:Westervelt}, let us vary the amplitude $A$ of a pulse $A U_0(\theta)$, where $\theta$ is the travel time along the ray minus $t$. We would like to reconstruct $\kappa(x)>0$ from the amplitude $A_c$ at which a shock first forms at the detector.

After correction for geometrical spreading, the Burgers approximation~\cite{HaBl-Book98,EpSt-SIAM24} along a ray $\gamma$ gives~\eqref{EQ:Burgers} with time variable $\int_0^s w(s')\kappa(\gamma(s'))\,ds'$. Here $w>0$ is known. Since the first shock forms at time $-1/(A\min U_0')$, we have
\[
\int_\gamma w\kappa\,ds=-\frac{1}{A_c(\gamma)\min_\theta U_0'(\theta)}.
\]
Suppose that $U_0'$ has a nondegenerate negative minimum. In the inviscid Burgers approximation, the shock strength grows like the square root of the time elapsed since shock formation. For $A$ slightly larger than $A_c$, this time at the detector is of order $A-A_c$. Since the rate of energy loss is proportional to the cube of the shock strength, the accumulated energy loss is of order $(A-A_c)^{5/2}$. Can we rigorously justify this calculation as $b\downarrow0$? It is also interesting to compare the accuracy of the reconstruction from $A_c$ with that from the loss in $\int u^2\,dt$.

\paragraph{[O7] Measurements for inverse bifurcation problems.} In the Swift-Hohenberg equation, let $a$ be a linear combination of $N$ known real Fourier modes and $\lambda_c(a)$ be simple. In Section~\ref{SUBSEC:Bifurcation} we used $N$ weights but only one number for each weight. We now seek the smallest number $K$ of weights, chosen independently of $a$, that determine $a$ from
\[
\lambda(\alpha),\qquad \alpha^{-2}\int_\Omega b_j u^2\,dx,\quad 1\le j\le K,\qquad 0<\alpha=\|u\|_{L^2(\Omega)}<\alpha_0.
\]
We linearize at a constant $a$ on the unit periodic box in $\bbR^2$, where $u=\alpha$. Let $h$ be a perturbation satisfying $-\Delta h=\mu h$ with some $\mu>0$. For such a perturbation, the variation of $\lambda$ is zero. The variation of the $j$th normalized integral is
\[
\frac{2\int_\Omega b_jh\,dx}{(1-\mu)^2-1+2\alpha^2}.
\]
If the eigenspace of $\mu$ has more than $K$ of the $N$ modes, we can find a combination of them, $h\ne0$, such that $\int_\Omega b_jh\,dx=0$ for all $j$. Therefore, the data do not change to first order. This means that we cannot expect Lipschitz stability in general.

The situation is similar for modes with different $\mu$. To see that, let us take all $N$ modes with frequency $2\pi\ell$, $|\ell|\le L$, and $\|b_j\|_{L^2(\Omega)}=1$. A fixed positive fraction of these $N$ modes satisfy $L/2\le|\ell|\le L$. For those modes, the denominator above is of order $N^2$. Each term in the expansion of the linearized data in powers of $\alpha^2$ gives us $K$ linear conditions on $h$. Given any small enough $c>0$, we can therefore find a unit $h$ on these modes such that the first $M=\lfloor cN/K\rfloor$ terms vanish. In the uniform norm over $0<\alpha<\alpha_0$, the remainder for each weight is bounded by $(C\alpha_0^2/N^2)^M$. If $K=o(N)$, the Lipschitz constant for reconstructing $a$ from the constant solutions thus grows faster than any power of $N$. It would be useful to determine how many branches and weights are needed for polynomial growth, especially when only stable solutions can be observed.

\paragraph{[O8] Reconstruction of the running cost from several equilibria.} For the inverse problems for mean field games discussed in Section~\ref{SUBSEC:MFG}, let us take $\Omega=\mathbb T^n$ of volume one, $\eta=1$, $H(p)=|p|^2/2$, $G=0$ and $F(x,m)=a(x)(m-1)$ in~\eqref{EQ:MFG}. With $m_0\equiv1$ the equilibrium $(0,1)$ gives us no information on $a$. It is unique for $a\ge0$. Suppose that $a$ is negative in part of $\Omega$ and that other equilibria bifurcate at $T_1<T_2<\dots$. At a simple bifurcation we can measure $T_j$ and the limiting direction $v_j(\cdot,0)$ of $u(\cdot,0)$ along the branch, where $(v_j,r_j)$ spans the kernel of the linearized system and $v_j(\cdot,0)\ne0$.

For $n=1$, we would like to determine which perturbations of $a$ we can reconstruct stably from $T_1$ and the direction of $v_1(\cdot,0)$, and how much we gain by observing the next bifurcation.

\paragraph{[O9] Reconstruction of the Bernoulli coefficient.} With constant boundary values we needed unstable solutions in Section~\ref{SUBSEC:Freebdy} to move the free boundary through the whole disc. Let us now vary $g$ on $\partial\Omega$ and use only minimizers of the Alt-Caffarelli functional~\cite{AlCa-JRAM81}. We can compute the minimum
\[
\mathcal E_Q(g)=\min_{v=g \text{ on } \partial\Omega}\int_\Omega\big(|\nabla v|^2+Q^2\chi_{\{v>0\}}\big)\,dx
\]
by integrating $2\int_{\partial\Omega}g\,\partial_\nu u_{tg}\,ds$ in $t$ from $0$ to $1$, where $u_{tg}$ minimizes the energy for $tg$.

For $Q=1$ and $g=(x\cdot\omega-s)_+$, $|\omega|=1$, the minimizer is $(x\cdot\omega-s)_+$ itself. Taking $Q^2=1+\eps q$, we thus obtain
\[
\frac{d}{d\eps}\,\mathcal E_Q(g)\Big|_{\eps=0}=\int_{\Omega\cap\{x\cdot\omega>s\}}q(x)\,dx .
\]
Applying $-\partial_s$ gives us the Radon transform of $q$~\cite{Natterer}. This gives much better stability than we expect for the free boundary from one pair of Cauchy data~\cite{AlBeRoVe-ASNSP00}. The problem is to reconstruct $Q$ close to $1$ from the minimum energies with the same loss of derivatives as in the linearized problem.

\paragraph{[O10] Reconstruction of a potential from one branch of bound states.} In Proposition~\ref{PROP:NLS} we used all the branches of bound states to reconstruct $V$. We used, however, only a very small portion of each branch. We would like to reconstruct $V$ near zero in $L^2(0,1)$ from $u_E'(0)$ and $u_E'(1)$ on the positive branch of~\eqref{EQ:NLS Stationary} with $p=3$, $E>\mu_1(V)$. A first step is to establish the completeness of the products $u_Ev_E$ in the even subspace described in Section~\ref{SUBSEC:NLS}.

For smooth potentials, we are also interested in a local result similar to that of Gesztesy and Simon~\cite{GeSi-CMP00}. More precisely, for $0<x_0<1$, we would like to show that $V_1=V_2$ on $(0,x_0)$ if for every $\epsilon>0$
\[
|u_1'(0)-u_2'(0)|=O\big(e^{-(1-\epsilon)\sqrt{2E}\,x_0}\big),\qquad E\to\infty ,
\]
where $u_j$ corresponds to $V_j$. For measurements over a bounded range of energies, we would like to estimate the reconstruction error in terms of $x_0$ and this range.

\section*{Acknowledgments}

The author would like to thank the anonymous referees and Yimin Zhong (Auburn University) for their constructive comments that improved the quality of this work. The author is partially supported by NSF grant DMS-2309802 and the Gordon and Betty Moore Foundation Award GBMF12801.

This expository paper originated from a short note the author wrote a few years ago for his PhD students who were looking for interesting inverse problems to write their theses on. He would like to thank Beiji Chen, Yan Cheng, and Nathan Soedjak for their feedback on previous versions of this document.

\section*{Declaration of Generative AI}

During the revision of this work, the author used ChatGPT Pro to check for typos and inconsistencies in notation, and to improve readability and language flow. ChatGPT was also used to generate the diagram in Figure~\ref{FIG:Data} and to formulate Theorem~\ref{THM:Bernoulli} and part of its proof. A significant number of closely related references were suggested by ChatGPT. The author takes full responsibility for the scientific content of this expository work.

{\small

}

\end{document}